\documentclass[12pt, reqno]{amsart}
\usepackage{paper_style}

\usepackage[csfont, paper]{std_math}

\usepackage{local}
\usepackage{Changing_Macros}

\makeatletter
\renewcommand{\l@subsection}{\@tocline{2}{0pt}{2.5em}{}{}}
\renewcommand{\l@subsubsection}{\@tocline{3}{0pt}{4em}{}{}}
\makeatother
\IfFileExists{./\foldername/0_abstract.tex}{}{}

\hypersetup{pdfauthor={Segev Gonen Cohen}
	,pdftitle=Rigidity of actions of lattices in split p-adic groups and a derivative growth gap
	,urlcolor=blue
	,citecolor=red
    ,linkcolor=blue
	,colorlinks=true
}
\begin{document}
		
	%auto-ignore
\title[Rigidity of actions of $p$-adic lattices]{Rigidity of actions of lattices in split $p$-adic groups and a derivative growth gap}
\author{Segev Gonen Cohen}
\address{Department of Mathematics, ETH Zürich, Zürich, Switzerland}
\email{segev.gonencohen@math.ethz.ch}

\thanks{The author acknowledges the support of FNS (Fonds National Suisse, no. 10.003.145).} 

% \funding{Institut Henri Poincaré (UAR 839 CNRS-Sorbonne Université) and LabEx CARMIN (ANR-10-LABX-59-01)}


\date{\today.}
	%auto-ignore
\begin{abstract}
    We prove that every $C^{1+\tau}$-action of a lattice in a split higher-rank $p$-adic group on a closed manifold of sufficiently low dimension preserves a Hölder continuous Riemannian metric. Our dimension bound grows quadratically in the rank, improving upon previous linear bounds. The main ingredient is a quantitative \(p\)-adic analogue of the `nonresonance implies invariance' principle introduced in \cite{brown_invariant_2022}, combined with a Superrigidity trick inspired by \cite{an_brown_zhang_2024_zimmers_conjecture_nonsplit}. Furthermore, we obtain a restriction on the derivatives of $C^1$-actions of such lattices on manifolds in all dimensions; either the action is by isometries, or derivatives grow sufficiently fast in prescribed directions. This work fits within the Zimmer Programme and related conjectures.
\end{abstract} 
	\maketitle

    \tableofcontents

	%%%%%%%%%%%%%%%%%%%%%%%%%%%%%%%%%%%%%%%%%%%%%%%%%%%%%%%%%%%
    \renewcommand{\thetheo}{\Alph{theo}}
\setcounter{theo}{0}
    
	\section{Introduction}
\label{sect:introduction}

In recent years, the study of actions of lattices in higher-rank Lie groups on manifolds has produced results of considerable influence. Many of them follow from the breakthrough work of Brown, Fisher, and Hurtado \cite{brown_zimmers_2020}, in which the actions on manifolds of low enough dimension are shown to be trivial. In the sequel, we refer to works built around this as using the \emph{BFH strategy}. In this work, we continue this study, investigating lattices in higher-rank split groups over non-Archimedean fields of characteristic 0. For ease of exposition, in this introduction we will restrict ourselves to $G = \SL_n(\bbQ_p)$ for $n\geq 3$. Let $\Gamma \leq G$ be a lattice, that is a discrete subgroup of finite covolume. It is a standard fact that in the non-Archimedean setting, these lattices are in fact uniform. Let $A =\{ \diag(p^{k_1}, \cdots , p^{k_n}):\sum k_i = 0\} $, and $B$ the group of upper triangular matrices.

$M$ will always denote a compact, connected, real manifold without boundary, and for some $r\geq 1$, $\Diff^r(M)$ will denote its group of $C^r$-diffeomorphisms, equipped with the $C^r$-topology. If $r = k + \tau$ for some $k \in \bbN$ and $0 < \tau < 1 $, we simply mean that the diffeomorphisms are $C^k$, and that their $k^{th}$ derivatives are $\tau$-Hölder continuous. We always assume that $M$ comes equipped with a background Riemannian metric $\eta$, the choice of which will be immaterial.

In \cite[Theorem~A']{cohen2026actionslatticespadicsarithmetic}, it is shown that if $\dim M < n-1$, then any homomorphism $\alpha:\Gamma\to \Diff^1(M)$ has finite image, and the same holds at dimension $n-1$ if the action is further assumed to be volume-preserving. Our main result improves the dimension bound to one that is quadratic in $n$. We will provide some historical context, motivations, and further commentary later in the introduction.

\begin{theo}
    \label{theo:superrigidity_argument_for_SL_n}
    Let $\alpha:\Gamma \to \Diff^{1+\tau}(M)$ be an action for some $\tau >0$. Suppose that either
    \begin{enumerate}
        \item \label{theo:superrigidity_argument_for_SL_n:a} $\dim M < \lfloor\frac{(n-1)^2}{2}\rfloor$, or
        \item \label{theo:superrigidity_argument_for_SL_n:b} $\dim M = \lfloor\frac{(n-1)^2}{2}\rfloor$ and $\alpha(\Gamma)$ preserves a $C^1$-volume form. 
    \end{enumerate}
    Then $\alpha(\Gamma)$ preserves a H\"{o}lder continuous Riemannian metric.
\end{theo}

This is a special case of Theorem~\ref{theo:superrigidity_argument}, which holds for all higher-rank almost-simple split groups over non-Archimedean local fields of characteristic 0.

We note that by the Myers-Steenrod Theorem \cite{Myers_Steenrod}, the Isometry group of $M$ with respect to a $C^2$-Riemannian metric is a compact Lie group $L$, of dimension at most $\frac{m(m+1)}{2}$, where we set $m = \dim M$. This holds even if the Riemannian metric is only assumed to be H\"{o}lder-continuous, as will be the case in Theorem~\ref{theo:superrigidity_argument}; see for example \cite[\S~2.3]{brown_zimmers_2020}.

So the conclusion of Theorem~\ref{theo:superrigidity_argument_for_SL_n} is that if $\dim M$ is low enough, then $\alpha$ must in fact be a homomorphism $\Gamma \to L$. In case that the image of $\alpha$ is infinite, standard arguments coming from Margulis' Superrigidity and Arithmeticity Theorems can completely classify these. In the setting of lattices in $\SL_n(\bbQ_p)$ one obtains (see for example \cite[\S~2]{cohen2026actionslatticespadicsarithmetic} and \cite[\S~2.3]{brown_zimmers_2020}) that there is some $r \geq 1$ such that $L$ contains a closed subgroup isogenous to $\SU_n(\bbR)^r$, which further restricts the possible values of $\dim M$. Specifically, if $\Gamma \leq G$ is a lattice and $\dim M < 2n-2$ (for $n\neq 4$, for $n = 4$ the correct bound is $\dim M < 5$), any action by isometries must in fact be trivial (that is, $|\alpha(\Gamma)|<\infty$). We record this in Proposition~\ref{prop:d(G)}.

\subsection{The Zimmer Programme}

We provide a very brief overview of the Zimmer Programme, see \cite{Fisher2019GroupsActingOnManifoldsZimmer} for a detailed survey before the Brown-Fisher-Hurtado breakthrough \cite{brown_zimmers_2020}. Recall that Margulis' Superrigidity Theorem \cite[Theorem~VII.5.6]{Margulis1991} essentially states that a representation $\rho:\Gamma \to \GL(m,\bbR)$ extends, up to finite index and bounded error, to one of $G$. The Zimmer Programme, loosely framed, can be viewed as the question of how much this extends to non-linear representations, that is representations $\alpha:\Gamma\to \Diff^1(M)$. For $p$-adic groups, Zimmer posed the following:

\begin{conjecture}{{\cite[pg.~7]{zimmer_volume_1984}}}
\label{conj:Zimmer}
    Let $k$ be a non-Archimedean local field of characteristic 0, and $\bbG$ be an almost $k$-simple group of $k$-rank at least 2. Then any smooth, volume-preserving action of a lattice $\Gamma \leq \bbG(k)$ on a closed connected manifold $M$ factors through a compact group.
\end{conjecture}

Thus Theorem~\ref{theo:superrigidity_argument_for_SL_n}, and its full form Theorem~\ref{theo:superrigidity_argument}, can be viewed as confirming the conjecture up to a dimension that grows quadratically in the rank, for split groups, without assuming that the action is even measure preserving. In this form, we view Theorem~\ref{theo:superrigidity_argument_for_SL_n} as a positive solution to \cite[Conjecture~1]{cohen2026actionslatticespadicsarithmetic} in regularity $C^{1+\tau}$, although we believe that it should hold without any dimension restriction on $M$.

\begin{rem}
\label{rem:Lee-Miller-1}
    As this work was in its latter stages, Conjecture~\ref{conj:Zimmer} was proven by Homin Lee and Nick Miller, \cite[Theorem~1.8]{LeeMiller2026}. We comment briefly on their method later in the introduction. We note however that Theorem~\ref{theo:superrigidity_argument_for_SL_n} (and its full version Theorem~\ref{theo:superrigidity_argument}) are not subsumed by \cite[Theorem~1.8]{LeeMiller2026}, since Theorem~\ref{theo:superrigidity_argument_for_SL_n}~(a) concerns actions which a priori do not preserve a measure on $M$, and the allowed regularity in (b) is more permissive than that allowed in \cite{LeeMiller2026}.
\end{rem}

Although it may seem surprising at first sight, lattices in $p$-adic groups admit abundant actions on manifolds, coming from compact real forms. For example, any action of $\SU_n(\bbR)$ on a manifold gives one (by isometries) of any lattice $\Gamma \leq G$, see \cite[Examples~3.1~\&~3.2]{cohen2026actionslatticespadicsarithmetic} for further details and discussion. We remark that if one considers actions by homeomorphisms, then there are many actions that need not be by isometries, see \cite[Remark~8]{GonenCohen2026} and the discussion therein.

\subsection{Overview of the BFH strategy}

The BFH strategy involves three main steps, which we now briefly describe. These are by now considered standard and have been implemented in \cite{brown_zimmers_2020, BrownFisherHurtado2020, BFH21, Zhang2018, brown_c1_2022, an_brown_zhang_2024_zimmers_conjecture_nonsplit, cohen2026actionslatticespadicsarithmetic}, see also the surveys \cite{brown_entropy_2019, Cantat2019, fisher_recent_2019}. Suppose that we are given an action $\alpha:\Gamma\to \Diff^{1+\tau}(M)$ for some $\tau > 0$. Recall that $\Gamma$, being a uniform lattice in a locally compact group, is finitely generated. Let $\ell$ be the length function with respect to some finite symmetric generating set. 

\subsubsection*{Step 1: Uniform Subexponential Growth of Derivatives}

The following is the key definition, which has historical precedent, but was first distilled into its modern form in the work \cite{hurtado2020burnside}.

\begin{defn}
    The action $\alpha$ has \emph{Uniform Subexponential Growth of Derivatives (USGD)} if for every $\varepsilon > 0$ there is a $C_\varepsilon <\infty$ such that
    \begin{equation*}
        \sup_{y\in M}\|D_y\alpha(\gamma)\| \leq C_\varepsilon e^{\varepsilon\ell(\gamma)}.
    \end{equation*}
\end{defn}

The goal is then to show that if $\dim M$ is low enough, then any action must have USGD. To do this, one first constructs the \emph{suspension space} $M^\alpha$, defined as follows. Consider $G\times M$ with the right-$\Gamma$-action given by
\begin{equation*}
    (g,y) \cdot \gamma := (g\gamma, \alpha(\gamma^{-1})y)
\end{equation*}
and the left-$G$-action $g'\cdot (g,y)= (g'g,y)$. These actions commute, and so the $G$-action descends to one on 
\begin{equation*}
    M^\alpha := (G\times M)/\Gamma.
\end{equation*}
This is a fiber bundle over $G/\Gamma$ with fibers homeomorphic to $M$, in fact the projection $\pi:M^\alpha \to G/\Gamma$ is $G$-equivariant. In Section~\ref{sect:suspension} we construct this space in detail, in our setting it is homeomorphic to $G/\Gamma \times M$, and so we will typically denote a point $z\in M^\alpha$ as $z = (x,y)$, and the corresponding $G$-action via $g(x,y) = (gx,\alpha(\gamma_x(g))y)$, where $\gamma_x:G\to \Gamma$ is the \emph{return cocycle}, to be defined in Section~\ref{sect:Lie_theory}.

Then supposing that $\alpha$ fails to have USGD, one constructs a measure $\mu$ on $M^\alpha$ that is $B$-invariant, projects under $\pi$ to the Haar measure $m_{G/\Gamma}$ on $G/\Gamma$, and has a nonzero top Lyapunov exponent for the trivialised $G$-action on $M$. See Section~\ref{sect:smooth_dynamics} for the precise definitions, for the purposes of the introduction it suffices to know that, as a consequence of Zimmer's Cocycle Superrigidity, this is impossible if $\mu$ happens to be $G$-invariant (we record this in Proposition~\ref{prop:zimmer_superrigidity_gives_USG-D}). Thus the key step, and the one that accounts for the most restrictive dimension restriction in statements similar to Theorem~\ref{theo:superrigidity_argument_for_SL_n}, is showing that if $\dim M$ is sufficiently small, then any $B$-invariant measure on $M^\alpha$ must in fact be $G$-invariant. It is this type of measure rigidity statement that we seek, and we will describe this later in the introduction.

\subsubsection*{Step 2: Strong Property (T)}

Once one has established that $\alpha$ has USGD, one considers the induced action of $\Gamma$ on a suitable Sobolev space of symmetric 2-forms on $M$. Strong Property (T) of Lafforgue, introduced in \cite{Laf08} and proved there also for $\SL_n(\bbQ_p)$ for $n\geq 3$, then gives a $\Gamma$-invariant H\"{o}lder-continuous Riemannian metric on $M$, as is required in the conclusion of Theorem~\ref{theo:superrigidity_argument_for_SL_n}.

\subsubsection*{Step 3: Margulis Superrigidity} As described after the statement of Theorem~\ref{theo:superrigidity_argument_for_SL_n}, once one has that $\alpha$ is in fact a homomorphism into a compact Lie group, standard techniques can be used to deduce finiteness in low enough dimensions.

We state the main results in Steps 2 and 3 explicitly in Section~\ref{sect:consequences}, in particular see Theorem~\ref{theo:Strong_Property_T} and Proposition~\ref{prop:d(G)}. We defer to \cite{cohen2026actionslatticespadicsarithmetic, brown_zimmers_2020, Cantat2019} for a more complete discussion. 

\begin{rem}
\label{rem:Lee-Miller-2}
    We comment briefly on the recent results of Lee-Miller \cite{LeeMiller2026}, see also Remark~\ref{rem:Lee-Miller-1}. In \cite{LeeMiller2026}, building on ideas present in works of Rodriguez Hertz-Wang \cite{RodriguezHertzWang2026, RodriguezHertzWang2026b}, they prove a result \cite[Theorem~1.4]{LeeMiller2026} that essentially gives the invariant continuous Riemannian metric required, without needing to pass to the suspension space, and using only Property (T). We defer to \cite{LeeMiller2026} for further discussion, but remark that their results considerably weaken the required measure rigidity result in Step 1, this is what results in their confirmation of Conjecture~\ref{conj:Zimmer}, specifically \cite[Theorem~1.8]{LeeMiller2026}. Notably, one just needs to construct \emph{any} $G$ invariant measure on $M^\alpha$, rather than showing that \emph{every} measure that satisfies some properties must be $G$-invariant. Since the majority of this work is devoted to studying consequences of the \emph{failure} of $G$-invariance, we do not implement this.
\end{rem}

\subsection{Measure rigidity and derivative growth gaps}

We describe the measure rigidity results that we obtain. A key feature is that they do not depend on the dimension of $M$.

We say that a Borel probability measure $\mu$ on $M^\alpha$ is a \emph{Haar lift} if $\pi_*\mu = m_{G/\Gamma}$ is the Haar measure on $G/\Gamma$. Often, the key dimension restriction occurring in works on Zimmer programme arises from showing that a $B$-invariant Haar lift is in fact $G$-invariant when $\dim M$ is small enough.

For $i \neq j$, let $u_{ij}(t) = I + tE_{ij}$, and let $U_{ij} = \{u_{ij}(t):t\in \bbQ_p\}$ be the group of unipotent matrices. For $a = \diag(a_i)\in A$, let $\beta_{ij}(a) = \log |a_i/a_j|_p$, where $|\cdot|_p$ is the usual absolute value on $\bbQ_p$. The $\beta_{ij}$ are the roots of $G$ for its diagonal subgroup, and correspond to the exponential rate of expansion or contraction of $U_{ij}$ under conjugation by $a$.

Suppose that $\mu$ is an $A$-invariant and $A$-ergodic measure on $M^\alpha$. By Oseledets' Multiplicative Ergodic Theorem, there are functionals $\lambda_i(\cdot,\mu):A\to \bbR$ for $i =1, \ldots, k$ for some $k \leq \dim M$, and $d_i = d_{\lambda_i}\geq 1$, such that at almost every $(x,y)\in M^\alpha$, there is a corresponding $d_i$-dimensional subspace of $T_yM$ which $\gamma_x(a)$ contracts or expands asymptotically at rate $\lambda_i(a,\mu)$. These are called \emph{Lyapunov functionals}, and we give their precise definitions and important consequences in Section~\ref{sect:smooth_dynamics}. Our first result is that the Lyapunov exponents control the failure of $\mu$ to be $U_{ij}$-invariant, for any $i\neq j$. This is a special case of Theorem~\ref{theo:root_estimate}.

\begin{theo}
\label{theo:root_estimate_imprecise}
    Let $\alpha:\Gamma\to \Diff^1(M)$ be an action, with corresponding suspension space $M^\alpha$. Let $\mu$ be an $A$-invariant and $A$-ergodic Haar lift, and suppose that it is not $U_{ij}$-invariant for some $i\neq j$. Then for every $a \in A$ with $\beta_{ij}(a)>0$, we have that
    \begin{equation*}
        \beta_{ij}(a) \leq \sum_{\lambda_k(a)>0} d_k \lambda_k(a).
    \end{equation*}
\end{theo}

In particular, this tells us that if a Haar lift fails to be $G$-invariant, it should be because of some fast growth of derivatives of the action. In the spirit of the BFH strategy therefore, this tells us that either $\alpha$ has USGD or its derivatives grow fast, we refer to this as a \emph{growth gap}, which we now describe.

For any linear isomorphism $T:\bbR^m\to \bbR^m$, consider the quantity
\begin{equation*}
    J(T):= \sum_{i=1}^m \max\{0,\log(s_i(T))\},
\end{equation*}
where the $s_i$ are the singular values of $T$. For any $\gamma \in \Gamma$, define the \emph{expansion rate} of it to be 
\begin{equation*}
    e(\gamma) := \sup_{y\in M}J(D_y\alpha(\gamma)).
\end{equation*}
For any $a\in A$ and $k\in \bbN$, we set
\begin{equation*}
    e_k(a) = \int_{G/\Gamma}e(\gamma_x(a^k))\, dm_{G/\Gamma}(x)
\end{equation*}
and let $e_\infty(a) :=\inf_{k\geq 1}\frac{1}{k}e_k(a) = \lim_{k\to \infty }\frac{1}{k}e_k(a)$. The following is a special case of Theorem~\ref{theo:C^1-derivative-growth-gap}.

\begin{theo}[Derivative-growth gap]
\label{theo:C^1-derivative-growth-gap_imprecise}
    Let $\alpha:\Gamma\to \Diff^1(M)$ be an action. Either $\alpha$ has USGD, or 
    \begin{equation*}
     \max_{i\neq j}\beta_{ij}(a) \leq e_\infty(a)
    \end{equation*}
    for all $a\in A \setminus\{e\}$. In particular, if for some $a\in A\setminus \{e\}$ and $k\in \bbN$ we have
    \begin{equation*}
     \max_{i\neq j}\beta_{ij}(a) > \frac{1}{k}\int_{G/\Gamma}e(\gamma_x(a^k))\, dm_{G/\Gamma}(x)
    \end{equation*}
    then $\alpha$ has USGD.
\end{theo}

\begin{rem}
    This can be viewed as a spectral gap property. Indeed, by looking at a suitable representation on a Sobolev space of symmetric 2-forms, a similar result can be obtained assuming that $G$ has Strong Property (T). However, our approach gives a better gap than is known to be possible from just Strong Property (T), at least for the groups considered in this work. We note that Theorem~\ref{theo:C^1-derivative-growth-gap_imprecise} uses both the fact that $G$ is higher-rank, and Zimmer's Cocycle Superrigidity Theorem, and makes no use of Property (T).
\end{rem}

In the case that the action is further assumed to be $C^{1+\tau}$, there is a general philosophy introduced by Brown, Rodriguez-Hertz, and Wang \cite{brown_invariant_2022}, that goes by the slogan \emph{nonresonance implies invariance}, which we now recall.

\begin{defn}
    A root $\beta$ of $G$ is said to be \emph{resonant} for some Lyapunov exponent $\lambda_i$, if there is a constant $c_i > 0$ such that $\lambda_i = c_i\beta$. We let $r(\beta)$ be the set of Lyapunov exponents for which $\beta$ is resonant. A root is called \emph{nonresonant} if it is not resonant for any Lyapunov exponent $\lambda_i$.
\end{defn}

The general principle is then that one automatically gains invariance for Haar lifts in nonresonant directions, without any dimension restrictions on $M$. This, for actions of lattices in real Lie groups, is one of the main results in \cite{brown_invariant_2022}, building on the machinery developed in \cite{brown_smooth_2023}, and was used to obtain the measure rigidity results in key works using the BFH strategy, including \cite{brown_zimmers_2020, BrownFisherHurtado2020, BFH21}, and related results around the Zimmer Programme, including \cite{brown_boundary_2024}. 

Using special facts about the geometry of $\bbQ_p$, we can prove that nonresonance implies invariance for Haar lifts on $M^\alpha$. In fact, we can provide a lower bound on the size of the Lyapunov exponents in resonant directions, which further restricts non-isometric actions of $\Gamma$. The following is a special case of Theorem~\ref{theo:resonance}.

\begin{theo}[Nonresonance implies invariance]
    \label{theo:resonance_imprecise}
    Let $\alpha:\Gamma\to \Diff^{1+\tau}(M)$ be an action for some $\tau>0$, with corresponding suspension space $M^\alpha$. Let $\mu$ be an $A$-invariant and $A$-ergodic Haar lift, and suppose that it is not $U_{ij}$-invariant for some $i\neq j$, with corresponding root $\beta_{ij}$. Then for every $a \in A$ with $\beta_{ij}(a)>0$, we have that
    \begin{equation*}
        \beta_{ij}(a) \leq \sum_{\lambda\in r(\beta_{ij})} d_\lambda \lambda(a).
    \end{equation*}
    In particular, if $\beta_{ij}$ is nonresonant then $\mu$ is $U_{ij}$-invariant.
\end{theo}

In \cite{brown_zimmers_2020}, the fact that nonresonance implies invariance is used, together with some simple root combinatorics, to obtain measure rigidity results up to dimensions that exceed the rank for split simple groups not of type $A_n$ (but which still grow linearly in the rank). We could carry out proofs along the same lines in the $p$-adic setting, and obtain results in dimensions that exceed those of \cite{cohen2026actionslatticespadicsarithmetic} for groups that are not of type $A_n$. However, using a Superrigidity trick inspired by \cite{an_brown_zhang_2024_zimmers_conjecture_nonsplit}, we are able in the $p$-adic setting to obtain the dimension bounds in Theorem~\ref{theo:superrigidity_argument_for_SL_n}, which are significantly higher in virtually every case.

One can also use Theorem~\ref{theo:resonance_imprecise} to deduce a result similar to Theorem~\ref{theo:C^1-derivative-growth-gap_imprecise}, by considering the contributions of the Lyapunov exponents resonant to distinct roots. For any $a = \diag(p^{k_i})\in A$, let $a^+$ be the element obtained by permuting the diagonal entries so that $k_1 \leq k_2 \leq \cdots \leq k_n$. The following is a special case of Theorem~\ref{theo:C^1+tau_growth_gap_and_nonresonance}. 

\begin{theo}
\label{theo:C^1+tau_growth_gap_and_nonresonance_imprecise}
    Let $\alpha:\Gamma \to \Diff^{1+\tau}(M)$ be an action for some $\tau > 0$. Then either $\alpha$ has USGD, or there exists some $I \subsetneq \{1,\ldots,n-1\}$, containing no two consecutive numbers, such that $\frac{n(n-1)}{2}-|I| \leq \dim M$, and for every $a\in A$ we have
    \begin{equation*}
        \sum_{1 \leq i < j \leq n}\beta_{ij}(a^+) - \sum_{i\in I}\beta_{i,i+1}(a^+) \leq e_\infty(a).
    \end{equation*}
\end{theo}

\subsection{Relation to upcoming works}

In upcoming work \cite{Gonen_Cohen_semisimple}, we consider uniform irreducible lattices in semisimple and $S$-arithmetic groups. Let $G$ be such a group, isogenous to $\prod G_i$ where each $G_i$ is some simple group over a local field $k_i$ of characteristic zero, and $\Gamma \leq G$ a uniform irreducible lattice. Let $s(G_i)$ be such that for any compact real manifold of dimension strictly less than $s(G_i)$, any $B$-invariant measure on $M^\alpha$ is in fact $G_i$-invariant. Then our main result is that if $\dim M < \max_i s(G_i)$, any action $\alpha:\Gamma \to \Diff^3(M)$ extends (up to finite index) to one of a compact extension of $G$. This compact extension depends on $\Gamma$ and is defined as in Margulis' Arithmeticity Theorem \cite[Theorem~IX.1.11]{Margulis1991}. In particular, combining with the results of the present paper, we will establish the following result, and many similar to it.

\begin{theo}
    Let $G = \SL_n(\bbR) \times \SL_n(\bbQ_p)$ for $n \geq 3$, and $\Gamma \leq G$ a uniform irreducible lattice. Suppose that we have an action $\alpha:\Gamma \to \Diff^3(M)$, where $M$ is a compact real manifold without boundary. If $\dim M < \lfloor \frac{(n-1)^2}{2}\rfloor$, then $\alpha$ extends up to finite index to some continuous action $\tilde{\alpha}:\SL_n(\bbR) \times \SU_n(\bbR)^k\to \Diff^2(M)$ for some $k\geq 0$.
\end{theo}

We defer to \cite{Gonen_Cohen_semisimple} for further discussion around this result and others, and also for applications of the method to classifying actions of the group of $\bbQ$-points of almost simple groups defined over $\bbQ$.

\subsection*{Outline of this paper}

Section~\ref{sect:preliminaries} is devoted to recalling necessary definitions and concepts, and may be readily skimmed by the expert reader. In particular, Section~\ref{sect:Lie_theory} recalls some facts from the theory of algebraic groups over non-Archimedean local fields, Section~\ref{sect:smooth_dynamics} deals with results from smooth dynamics, and Section~\ref{sect:Entropy} is about the fundamentals of entropy theory.

In Section~\ref{sect:root_estimate} we prove Theorem~\ref{theo:root_estimate_imprecise}, in its full form Theorem~\ref{theo:root_estimate}. This is achieved by estimating the information one learns by applying some $a \in A\setminus \{e\}$ once, given that one already has  good knowledge of some large $a$-orbit on $M^\alpha$. This is an entropy calculation, and the two sides in the inequality in Theorem~\ref{theo:root_estimate} come from estimating an entropy in the base $G/\Gamma$ on the left, and in the fiber $M$ on the right.

Specifically, we perform entropy calculations on $b$-invariant sets, where $b$ centralises the root group we are interested in. This strategy, of considering isometric directions, works only in higher-rank; and is by now fairly standard in the theory of measure-rigidity. One can trace these ideas back to the key work of Katok and Spatzier \cite{KatokSpatzier1996,KatokSpatzier1998}, they appear recently also in \cite{einsiedler_symmetry_2018}; this latter work inspired ours.

In Section~\ref{sect:resonance} we prove Theorem~\ref{theo:resonance_imprecise}, in its general form Theorem~\ref{theo:resonance}. This follows by a similar entropy calculation as in Section~\ref{sect:root_estimate}, but this time assuming good knowledge of past and present orbits under the same element $b$ as before. In this way, we are able to contract away Lyapunov exponents that are nonresonant to $\beta$, by using either $b$ or $b^{-1}$ where required. This proof is technical, mostly since we need to approximate the Lyapunov exponents sufficiently well on sets of large measure, this explains the relative length of that proof.

Finally, in Section~\ref{sect:consequences} we prove Theorems~\ref{theo:superrigidity_argument_for_SL_n} (in the full form Theorem~\ref{theo:superrigidity_argument}) and Theorem~\ref{theo:C^1-derivative-growth-gap_imprecise} (in its full form Theorem~\ref{theo:C^1-derivative-growth-gap}), by collecting some standard results in the Zimmer Programme, and explaining how they relate to one another and combine.

\subsection*{Acknowledgements}

The author would like to thank Homin Lee for suggesting this problem, and Menny Akka, Manfred Einsiedler, and Andreas Wieser for helpful discussions over the course of this work.

\subsection*{Disclosure of AI use}

OpenAI's ChatGPT was used at various points over the course of this work. The key ideas are the author's own and predate the use of AI. The writing was done in its entirety by the author; AI was used to work out some of the technical details in the proof of Theorem~\ref{theo:resonance} to speed up the writing process. The author takes sole responsibility for the mathematical content herein.

    % \tableofcontents

    \setcounter{theo}{0}
\renewcommand{\thetheo}{\arabic{section}.\arabic{theo}}

    \section{Preliminaries}
    \label{sect:preliminaries}

    \subsection{Lie Theory}
\label{sect:Lie_theory}

We first recall some important facts we will need about the groups we are considering.

\subsubsection{The groups \texorpdfstring{$G$}{} and \texorpdfstring{$\Gamma$}{}}

Let $k$ be a non-Archimedean local field of characteristic 0, so it is a finite extension of $\bbQ_p$ for some $p$. Let $\mathcal{O}_k$ be its ring of integers, $\varpi$ be a uniformiser, and set $q_k = |\mathcal{O}_k/\varpi\mathcal{O}_k|$. We denote the valuation on $k$ by $\nu_k$ and the norm by $|\cdot|_k$, and normalise it so that $|\varpi|_k = q_k^{-1}$. Let $d_k = [k:\bbQ_p]$.

Let $\bbG$ be an almost-simple group defined over $k$. In all that follows, we will write $G = \bbG(k)$. Recall that its $k$-rank is defined to be the maximal $r$ such that there is a subgroup of $\bbG$ that is isomorphic over $k$ to $\bbG_m^r$, where $\bbG_m = \GL_1$ denotes the group of units. 

Recall that $\bbG$ is said to be \emph{$k$-split} if its $k$-rank is equal to its $\bar{k}$-rank, where $\bar{k}$ is its algebraic closure. Standard examples include $G = \SL_n(k)$ and $G = \SO_n(k)$ for $n\geq 5$; this is a key difference to the real case in which $\SO_n(\bbR)$ has $\bbR$-rank 0.

Let $\Gamma \leq G$ be a lattice, a discrete subgroup of finite covolume in $G$. It is a standard fact that in our setting, any such lattice is automatically uniform, see for example \cite{ratner1998} for a nice proof of this fact. Let $X = G/\Gamma$ be its homogeneous space, equipped with a left-invariant Haar probability measure $m_X$. Recall that by the Howe-Moore Theorem any $g \in G$ such that $g^n \to \infty$ in $G$ as $n\to \infty$ acts ergodically on $X$ for $m_X$.

Let $K$ be any compact-open subgroup of $G$ that acts freely on $X$ (in fact we can pick such a group independently of $\Gamma$, but this will not matter). Its orbits on $X$ are open, and thus there are only finitely many. On each orbit, choose a lift of one point, and extend it by $K$-equivariance to a lift of the whole orbit, this gives a continuous $K$-equivariant section $s:X\to G$. 

Consider the cocycle $G\times X \to \Gamma:(g,x) \mapsto \gamma_x(g)$ where $\gamma_x(g):= s(gx)^{-1}gs(x)$. This is indeed in $\Gamma$, and satisfies the cocycle identity $\gamma_x(gh) = \gamma_{hx}(g)\gamma_x(h)$. If we let $\mathcal{F} = s(X)$ be the fundamental domain for $\Gamma$ in $G$ defined by $s$, then $\gamma_x(g)$ is the unique element of $\Gamma$ such that $gs(x)\in \mathcal{F}\gamma_x(g)$. Notice that for any fixed $g$, $\{\gamma_x(g):x\in X\}$ is a finite set. Notice that if $g\in K$ then for all $x\in X$ we have $\gamma_x(g) = e$.

\subsubsection{Tori and root spaces}

Let $\bbT$ be the maximal $k$-split torus of $G$, say it is of rank $r$, and let $T= \bbT(k)$. Consider its cocharacters defined over $k$, namely $\bbX_*(\bbT):= \Hom_k(\bbG_m,\bbT) \cong \bbZ^r$. Let $A := \{\lambda(\varpi):\lambda \in \bbX_*(\bbT)\} \leq T$, we have that $A \cong \bbZ^r$ and $T = A \times T_c$, where $T_c$ is the unique maximal compact subgroup of $T$.

We have the adjoint representation $\Ad:G\to \GL(\mathfrak{g})$, where $\mathfrak{g}$ is the Lie algebra of $G$. We call the common eigenspaces for $\Ad(T)$ the \emph{root spaces}. Let $\mathbb{X}_*(\bbT) = \Hom_k(\bbT,\bbG_m)$ be the set of characters defined over $k$, for each $\chi$ consider the corresponding eigenspace
\begin{equation*}
    \mathfrak{g}_{\chi} = \{X\in \mathfrak{g}\mid \Ad(t) X = \chi(t)X \text{ for all }t\in T\},
\end{equation*}
We associate to $\chi$ the linear functional $\beta_\chi:A\to \bbR$ given by
\begin{equation*}
    \beta_\chi(a) := \log |\chi(a)|_k = -\nu_k(\chi(a))\log q_k.
\end{equation*}
Notice that $\beta_\chi/\log q_k$ is integer valued, and that the only character $\chi$ with $\chi(a) = 1$ for all $a\in A$ is the trivial one; in particular the map $\chi \mapsto \beta_\chi$ is injective.

There are some basic facts about root spaces that we will need, see for example \cite{Springer, Borel, Steinberg16} for more details and the proofs. We consider the (finite) set
\begin{equation*}
    \Sigma = \Sigma(G,T,k) = \{\beta_\chi \mid \chi \in \mathbb{X}_*(T), \ \beta_\chi \neq 0, \ \mathfrak{g}_{\chi} \neq 0\}.
\end{equation*}
For each $\beta\in \Sigma$, we denote by $\chi_\beta$ the unique character satisfying $\beta = \beta_{\chi_\beta}$, and write $\mathfrak{g}_\beta = \mathfrak{g}_{\chi_\beta}$. We note that
\begin{equation}
\label{eq:root_space_decomp}
    \mathfrak{g}=\Lie(Z_{G}(T))\oplus \left(\bigoplus_{\beta\in \Sigma}\mathfrak{g}_{\beta} \right)
\end{equation}
where $\Lie(Z_{G}(T))$, the Lie algebra of the centraliser of $T$ in $G$, coincides with the weight 0 subspace. In the case that $G$ is $k$-split, we have that $\Lie(Z_{G}(T)) = \Lie(T)$.

In fact $\Sigma$ is a root system in the real vector space $\mathfrak{a}^*:=\operatorname{Hom}_\bbZ(A,\bbZ)\otimes_\bbZ \bbR$, called the \emph{root system} of $G$ over $k$ (the space $\mathfrak{a}^*$ is simply the $\bbR$-valued linear functionals on $A$). Since $G$ is simple, $\Sigma$ is irreducible. The following results are all classical.

\begin{prop} 
\label{prop:root_facts}
    Let $\Sigma = \Sigma(G,T,k)$ be the root system for $G$ corresponding to the $k$-split torus $T$. Then 
    \begin{enumerate}[label = {(\roman*)}]
        \item The roots restricted to $A$ are defined over $\bbZ$;
        \item \label{prop:root_facts:commutator_relation} $[\mathfrak{g}_{\alpha},\mathfrak{g}_{\beta}] \subset \mathfrak{g}_{\alpha+\beta}$ if $\alpha\neq -\beta$, where it is understood that $\mathfrak{g}_{\alpha+\beta}=0$ if $\alpha +\beta \not\in \Sigma$;
        \item For any two nonzero roots $\alpha,\beta \in \Sigma$ such that $\alpha = c\beta$, then $c \in \{\pm \frac{1}{2},\pm 1,\pm 2\}$;
        \item To each $\beta \in \Sigma$ there corresponds a $k$-defined connected unipotent subgroup $U_\beta$, with Lie algebra $\mathfrak{g}_{\beta}$ if $2\beta\notin \Sigma$, and $\mathfrak{g}_{\beta}\oplus \mathfrak{g}_{2\beta}$ otherwise. If $G$ is $k$-split and simply-connected then the $U_\beta$ generate $G$.
        \item If $G$ is $k$-split then the root spaces $\mathfrak{g}_\beta$ are all one dimensional.
    \end{enumerate}
\end{prop}

Notice that for any root $\beta \in \Sigma$, we have that $\ker \beta = C_A(U_\beta)$. See \cite[Appendix A]{brown_zimmers_2020} for a complete classification of the possible $\Sigma$'s and their Dynkin diagrams. For any root system $\Sigma$ on a real vector space $V$ we have the following essential definition.

\begin{defn}
    A subset $\Delta \subset \Sigma$ is called a \emph{basis (or set of simple roots) of $\Sigma$} if $\Delta$ is a basis of $V$ as a vector space, and for any $\beta = \sum_{\alpha \in \Delta} c_i\alpha_i \in \Sigma$, all the $c_i$ are integers of the same sign.
\end{defn}

Each basis $\Delta$ defines a system of positive roots $\Sigma^+$, these are the roots $\gamma = \sum_{\beta\in \Delta}c_\beta \beta$ such that all the $c_\beta \geq 0$, and a system of negative roots $\Sigma^- = -\Sigma^+$. We collect some fundamental facts about bases, see for example \cite[Proposition~3.5(c)]{cohen2026actionslatticespadicsarithmetic} for the proof of (c).

\begin{prop}
\label{prop:bases_of_root_systems}
    Let $\Sigma$ be an irreducible root system on a real vector space $V$. Then
    \begin{enumerate}[label=(\alph*),ref=(\alph*)]
        \item Bases of $\Sigma$ are in one to one correspondence with the Weyl chambers;
        \item The Weyl group $W = W(\Sigma)$ acts irreducibly on $V$ and simply transitively on the set of bases;
        \item \label{prop:bases_of_root_systems:not_in_span}
        Let $0 \neq \lambda \in V$. Then there is some basis $\Delta = \{\beta_1,\ldots,\beta_r\}$ corresponding to the standard Dynkin diagram (as drawn in \cite[Appendix A]{brown_zimmers_2020}) such that $\lambda$ is not in the span of $\{\beta_2,\ldots,\beta_r\}$.
    \end{enumerate}
\end{prop}

\subsubsection{Parabolic subgroups}
\label{sect:parabolics}

Let $B$ be the Borel subgroup of $G$ associated to $\Delta$, this is the connected subgroup generated by $T$ and $\{U_\beta:\beta\in \Sigma^+\}$. It is a maximal connected solvable subgroup of $G$, and these are in one-to-one correspondence with the choice of basis of $\Sigma$ (resp. with the choice of system of positive roots of $\Sigma$). For $G = \SL_n(k)$, the Borel subgroup is the group of upper triangular matrices.

Recall that to each subset $I \subset \Delta$ we can define the parabolic subgroup $P_I := \langle B, U_{-\beta}:\beta\in I\rangle$. This gives an inclusion-preserving bijection between $\{I\subset \Delta\}$ and $\{P \leq G: P$ is closed and $B\leq P\}$. Under this identification, $B$ corresponds to $I = \emptyset$ and $G$ corresponds to $I = \Delta$. The root groups contained in $P_I$ are exactly those contained in $\Sigma^+ \cup (\Sigma^- \cap \langle I\rangle_\bbR)$. For any $\delta \in \Delta$, we denote the maximal parabolic $P_{\Delta\setminus \{\delta\}}$ by $P_\delta$, this should cause no confusion. The $P_\delta$ are the maximal connected proper subgroups of $G$.

\begin{rem}
    At various later points, we will obtain measures that are $A$ invariant and invariant under $\langle U_{\beta}:\beta\in \Sigma^+\rangle$, and treat them automatically as $B$-invariant. In fact, we are sweeping something under the rug; strictly speaking we should average them over $T_c$ to obtain something $T$-invariant. However, since this commutes with $A$ it won't cause us to lose any invariance, and since we are averaging over something compact we will not lose any non-zero top Lyapunov exponents when doing so. As such, we will not mention this further, to simplify notation.
\end{rem}

\subsubsection{the constants \texorpdfstring{$c(G)$}{} and \texorpdfstring{$d(G)$}{}}

We say that two simple roots $\beta_1,\beta_2$ are \emph{orthogonal} if $U_{\beta_1}$ and $U_{\beta_2}$ commute. This corresponds to the absence of an edge connecting $\beta_1$ to $\beta_2$ in the Dynkin diagram. We define the following key constant, which is easily seen to be independent of the choice of maximal $k$-split torus $T$ and set of simple roots $\Delta$:
\begin{equation*}
    c(G) := |\Sigma^+|-\max\{|I|:I \subset \Delta \text{ consists of pairwise orthogonal roots}\}.
\end{equation*}

For example, if $G = \SL(n,k)$ then the roots are $\beta_{ij}$ for $i\neq j$, where $\beta_{ij}(a) = \log |a_i/a_j|_k$. The corresponding root space is the space of matrices that are non-zero only in the $(i,j)$-entry. A system of positive roots is the set of $\beta_{ij}$ with $i < j$, and the corresponding system of simple roots are the $\beta_{i,i+1}$. In particular, $|\Sigma^+| = \frac{n(n-1)}{2}$, and the maximal set $I \subset \Delta$ consisting of pairwise orthogonal roots has size $\lfloor \frac{n}{2}\rfloor$. Hence $c(\SL(n,k)) = \frac{n(n-1)}{2} - \lfloor \frac{n}{2}\rfloor = \lfloor \frac{(n-1)^2}{2}\rfloor$.

For any $G = \bbG(k)$, consider its \emph{absolute type}, the root system over $\bar{k}$ (which is the same as $\Sigma(G,T,k)$ in the case that $G$ is $k$-split). To each there is a compact simple real Lie group of the same absolute type, the \emph{compact real form} of $G$, which we denote $G_{c}$. We then define the constant
\begin{equation*}
    d(G) := \min\{\dim(G_c/L) : L \leq G_c \text{ is a proper closed subgroup}\}. 
\end{equation*}
A table of the values of $c(G)$ for the simply connected almost simple $k$-split groups defined over $k$ is provided in Appendix~\ref{appendix:table_of_c(G)}.

    \subsection{Entropy}
\label{sect:Entropy}

In this section, $(Z,\mathcal{B}_Z,\mu)$ will denote a Borel probability space, where $\Bcal_Z$ denotes the Borel $\sigma$-algebra. We assume that the reader is comfortable with the theory of conditional expectation and conditional measures, see for example \cite[Ch.~5]{EinsiedlerWard2011} for a thorough introduction to these.

\subsubsection{Partitions and \texorpdfstring{$\sigma$}{}-algebras}

We first recall some necessary facts about partitions of $Z$ (see for example \cite[Appendix 1]{cornfeld_fomin_sinai_1982}). We say that two collections $\mathcal{C},\mathcal{C}'$ of measurable sets \emph{coincide or are equivalent} if for every $A\in \mathcal{C}$ there is some $A'\in \mathcal{C}'$ such that $\mu(A\triangle A') = 0$ and vice versa. That is, they are the same up to sets of measure 0.

For any partition $\xi$ of $Z$ consisting of measurable sets we can associate a complete $\sigma$-algebra $\sigma(\xi) \subset \mathcal{B}_Z$, consisting of measurable sets which coincide with unions of sets in $\xi$. Conversely to any sub-$\sigma$-algebra $\mathcal{A} \subset \mathcal{B}_Z$ we can associate a partition $\xi(\mathcal{A})$ such that $\sigma(\xi(\mathcal{A}))$ is equivalent to $\mathcal{A}$ mod 0.  It is not always the case that $\xi(\sigma(\xi))$ is equivalent mod $0$ to $\xi$, even in the case where all the $\xi$ are measurable sets; however to guarantee this it suffices to assume that $\sigma(\xi)$ is countably generated. In this case we say that the partition $\xi$ is \emph{measurable}. 

We say that a function is \emph{$\xi$-measurable} if it is measurable with respect to $\sigma(\xi)$. Given a partition $\xi$, for $z\in Z$ we denote by $[z]_\xi$ the partition element containing $z$; if $\sigma(\xi)$ is countably generated this is equivalently the atom of $z$ in $\sigma(\xi)$.  Given two partitions $\xi$, $\xi'$ we say that $\xi'$ is \emph{finer} than $\xi$, denoted $\xi \prec \xi' $, if every element of $\xi$ is a union of elements of $\xi'$ (mod 0), equivalently if $\sigma(\xi) \subset \sigma(\xi')$. We will often identify between partitions and the $\sigma$-algebras they generate, this will be of no issues since we will only do this when the $\sigma$-algebras will be countably generated; as such, we make no further comment on this. 

Given a collection $\Ccal_n$ of $\sigma$-algebras, their \emph{join} is the smallest $\sigma$-algebra containing their union, denoted $\bigvee_n \Ccal_n$. The join of two $\sigma$-algebras is simply denoted $\Ccal_1 \vee \Ccal_2$, and if $\Ccal_i= \sigma(\xi_i)$ it is easy to check that $\Ccal_1 \vee \Ccal_2 = \sigma(\xi_1 \vee \xi_2)$. Here for partitions $\xi_1$ and $\xi_2$ we recall that $\xi_1\vee \xi_2$ denotes the partition whose atoms consist of intersections of atoms in $\xi_1$ with atoms in $\xi_2$. For $\Ccal,\Ccal_n \subset \Bcal_Z$ sub-$\sigma$-algebras, we write $\Ccal_n \nearrow \Ccal$ if the $\Ccal_n$ are increasing (that is, $\Ccal_n \subset \Ccal_{n+1}$) and $\bigvee_n \Ccal_n$ is equivalent to $\Ccal$, and write $\Ccal_n \searrow \Ccal$ if they are decreasing and $\bigcap_n \Ccal_n$ is equivalent to $\Ccal$.

If $Z$ is equipped with a metric $d$, we define the \emph{mesh} of a partition $\xi$ to be 
\begin{equation*}
    \operatorname{mesh}(\xi):=\sup_{A\in \xi} \operatorname{diam}(A).
\end{equation*}
We say that a set $Z_\delta \subset Z$ is $\delta$-\emph{separated} if $d(z_0,z_1) \geq \delta$ for every pair $z_0 \neq z_1 \in Z_\delta$. It is \emph{maximal} if no point can be added to it while still remaining $\delta$-separated. For a discrete set $Z' \subset Z$, the corresponding \emph{Voronoi tessellation} is the partition given by the sets 
\begin{equation*}
    \{z \in Z: d(z,z_0) \leq d(z,z_1) \text{ for all } z_0 \neq z_1 \in Z'\},
\end{equation*}
for every $z_0 \in Z'$ (the boundaries can be assigned arbitrarily, while ensuring the atoms remain measurable).
 
\subsubsection{Entropy}

We recall some standard facts from entropy theory, for a general reference see \cite{Rokhlin1967}. Suppose that $\Acal,\Ccal \subset \Bcal$ are sub-$\sigma$-algebras, and that $\Ccal$ is countably generated. Then the \emph{conditional entropy of $\Ccal$ given $\Acal$} is defined to be
\begin{equation*}
    \Ent{\Ccal}{\Acal} := \int_Z -\log \mu_z^\Acal([z]_\Ccal)\, d\mu(z).
\end{equation*}

We will refer to $\Ccal$ as the \emph{measured} and $\Acal$ as the \emph{given} $\sigma$-algebra. We collect some facts about monotonicity and continuity of the entropy function in both the given and measured algebras. If $\Acal $ is equivalent to the trivial $\sigma$-algebra $\{\emptyset, Z\}$, we will denote $\Ent{\Ccal}{\Acal}$ by $H_\mu(\Ccal)$.

We will repeatedly use the following fundamental fact, often without explicit mention. Suppose that $\xi$ and $\eta$ are two finite partitions of $Z$, and suppose that every $\xi$-atom meets at most $C$-many atoms of $\eta$. Then
\begin{equation*}
    \Ent{\eta}{\xi} \leq \log C.
\end{equation*}
This fact is standard, and follows from Jensen's inequality applied to the function $x \mapsto -x\log x$.

\begin{prop}[Monotonicity and Continuity]
\label{prop:monotonicity_and_continuity}
    Let $\Acal,\Acal_n, \Ccal,\Ccal_n \subset\Bcal_Z$ be sub-$\sigma$-algebras for $n\geq 1$, and assume that $\Ccal$, $\Ccal_n$ are countably generated for all $n\geq 1$. Then
    \begin{enumerate}
        \item If $\Ccal_1 \subset \Ccal_2$ then $\Ent{\Ccal_1}{\Acal} \leq \Ent{\Ccal_2}{\Acal}$;
        \item If $\Ccal_n \nearrow \Ccal$ is an increasing sequence then
        \begin{equation*}
            \Ent{\Ccal_n}{\Acal} \longrightarrow \Ent{\Ccal}{\Acal}
        \end{equation*}
        as $n \to \infty$;
        \item If $\Acal_1 \subset \Acal_2$ then $\Ent{\Ccal}{\Acal_1} \geq \Ent{\Ccal}{\Acal_2}$;
        \item If $\Acal_n \nearrow \Acal$ is an increasing sequence and $\Ent{\Ccal}{\Acal_1} < \infty$, then
        \begin{equation*}
            \Ent{\Ccal}{\Acal_n} \longrightarrow \Ent{\Ccal}{\Acal}
        \end{equation*}
        as $n \to \infty$.
    \end{enumerate}
\end{prop}
We will refer to properties (a) and (c) as \emph{monotonicity} and (b) and (d) as \emph{continuity} of entropy. 

We now record how entropy behaves under the join operation, and some immediate consequences.

\begin{prop}[Additivity and consequences]
\label{prop:entropy_additivity}
    Let $\Acal,\Ccal_1,\Ccal_2 \subset \Bcal_Z$ be sub-$\sigma$-algebras, and suppose that $\Ccal_1$ and $\Ccal_2$ are countably generated. Then we have that
    \begin{equation}
    \label{eq:entropy_additivity}
    \Ent{\Ccal_1\vee\Ccal_2}{\Acal} = \Ent{\Ccal_1}{\Acal} + \Ent{\Ccal_2}{\Acal\vee\Ccal_1}.
    \end{equation}
    Furthermore, we have the equations
    \begin{equation}
    \label{eq:entropy_comparison_in_experiment}
        \Ent{\Ccal_1}{\Acal} - \Ent{\Ccal_2}{\Acal} = \Ent{\Ccal_1}{\Acal\vee \Ccal_2} - \Ent{\Ccal_2}{\Acal \vee \Ccal_1},
    \end{equation} 
    % \vspace{-0.4cm}
    \begin{equation}
    \label{eq:entropy_comparison_in_conditioning}
        \Ent{\Ccal_1}{\Acal} - \Ent{\Ccal_1}{\Acal\vee \Ccal_2} = \Ent{\Ccal_2}{\Acal} - \Ent{\Ccal_2}{\Acal \vee \Ccal_1}.
    \end{equation}
    If $\Ccal_3\subset \Bcal_Z$ is another countably generated sub-$\sigma$-algebra, then we have the inequality
    \begin{equation}
    \label{eq:changing_conditioning_entropy}
        \Ent{\Ccal_3}{\Acal \vee \Ccal_2} \leq \Ent{\Ccal_3}{\Acal \vee \Ccal_1}+  \Ent{\Ccal_1}{\Ccal_2}.
    \end{equation}
\end{prop}

\begin{proof}
    \eqref{eq:entropy_additivity} is the standard additivity of entropy,  and \eqref{eq:entropy_comparison_in_experiment} and \eqref{eq:entropy_comparison_in_conditioning} follow by expanding \eqref{eq:entropy_additivity} in two different ways (exchanging the roles of $\Ccal_1$ and $\Ccal_2$) and rearranging. For \eqref{eq:changing_conditioning_entropy} simply calculate
    \begin{align*}
        \Ent{\Ccal_3}{\Acal \vee \Ccal_2} & \leq \Ent{\Ccal_3 \vee \Ccal_1}{\Acal \vee \Ccal_2} \\
        & =  \Ent{\Ccal_3}{\Acal \vee \Ccal_2 \vee \Ccal_1} +\Ent{\Ccal_1}{\Acal \vee \Ccal_2} \\
        & \leq \Ent{\Ccal_3}{\Acal \vee \Ccal_1}+ \Ent{\Ccal_1}{\Ccal_2},
    \end{align*}
    where we used monotonicity in both the given and measured $\sigma$-algebras.
\end{proof}

\subsubsection{Conditional Entropy of a Transformation}

Let $T:Z\to Z$ be a $\mu$-preserving transformation. Then for any sub-$\sigma$-algebras $\Acal,\Ccal\subset \Bcal_Z$ such that $\Ccal$ is countably generated, it is easy to verify that
\begin{equation*}
    \Ent{\Ccal}{\Acal} = \Ent{T^{-1}\Ccal}{T^{-1}\Acal},
\end{equation*}
we will refer to this fact as \emph{invariance} of conditional entropy. For $a, b\in \bbZ_{\geq 0}$ and for any partition $\xi$ we introduce the notation 
\begin{equation*}
    \xi_a^b(T) := \bigvee_{j=-a}^{b}T^{-j}\xi.
\end{equation*}
If $T$ is assumed invertible, we allow for any $a,b\in \bbZ$. We will often drop the $T$ if it is clear from context. Let $\Acal \subset \Bcal_Z$ be a strictly invariant sub-$\sigma$-algebra, that is $T^{-1}(\Acal) = \Acal$, then we define
\begin{equation*}
    \ent{T,\xi}{\Acal} := \lim_{n\to \infty}\frac{1}{n} \Ent{\xi_0^{n-1}(T)}{\Acal} = \inf_{n\geq 1}\frac{1}{n}\Ent{\xi_0^{n-1}(T)}{\Acal},
\end{equation*}
where the second equality is by Fekete's lemma. Then the \emph{conditional entropy of $T$ given $\Acal$} is defined to be
\begin{equation*}
    \ent{T}{\Acal}:= \sup_\xi\{\ent{T,\xi}{\Acal}:H_\mu(\xi)<\infty\}.
\end{equation*}

We record the properties we will need.

\begin{prop}
    Let $(Z,\Bcal_Z,\mu,T)$ be a measure preserving system on a Borel probability space and let $\Acal \subset \Bcal_Z$ be a strictly invariant sub-$\sigma$-algebra. Then
    \begin{enumerate}
        \item $\ent{T^N}{\Acal} = N\ent{T}{\Acal}$ for $N\geq 1$;
        \item $\ent{T}{\Acal} = \ent{T^{-1}}{\Acal}$ if $T$ is invertible; and 
        \item If $\xi_1$ and $\xi_2$ are countable partitions with $H_\mu(\xi_i) <\infty$, then
        \begin{equation}
            \label{eq:changing_experiment_entropy}
            \ent{T,\xi_1}{\Acal} \leq \ent{T,\xi_2}{\Acal} + \Ent{\xi_1}{\xi_2}.
        \end{equation}
    \end{enumerate}
    
\end{prop}

    \subsection{Smooth Dynamics}
\label{sect:smooth_dynamics}

The final preliminaries we will need come from smooth dynamics. Let $M$ be a compact real manifold, without boundary, of dimension $m$.

\subsubsection{the suspension construction}
\label{sect:suspension}

Recall from Section~\ref{sect:introduction} that we defined the suspension space as $M^\alpha := (G\times M)/\Gamma$, on which $G$ acts by multiplication in the left coordinate. Consider the map $\Phi:X\times M \to M^\alpha:(x,y)\mapsto (s(x),y)\Gamma$, this is a $G$-equivariant homeomorphism when the space $X\times M$ is equipped with the $G$-action 
\begin{equation*}
    g\cdot (x,y) = (gx,\alpha(\gamma_x(g))y).
\end{equation*}
Thus from now on, we will use $M^\alpha$ to denote $X\times M$ with this action, and automatically identify $z\in M^\alpha$ with a pair $(x,y)$, often without explicit mention. We remark that for $g\in K$, the action is simply $g\cdot(x,y) = (gx,y)$. Notice that the $G$-equivariant projection map $\pi:M^\alpha \to X$ is canonical, and comes from the suspension construction; whereas the map $M^\alpha \to M: z \mapsto y$ depends on our choice of section $s$, and is not $G$-equivariant. This will be of no material difference to us, but is important to keep in mind nevertheless.

As in \cite{cohen2026actionslatticespadicsarithmetic}, we can define the \emph{fiberwise derivative cocycle} $\mathcal{D}:G\times M^\alpha \to \GL_{m}(\bbR)$ for the $G$-action on $M^\alpha$ by setting
\begin{equation*}
    \Dcal(g,z) := D_y\alpha(\gamma_x(g)).
\end{equation*}
By an easy calculation this is indeed a cocycle, see \cite[\S~4.4]{cohen2026actionslatticespadicsarithmetic}. Note that to do this, we took some measurable trivialisation $TM \cong M \times \bbR^m$.

\subsubsection{Oseledets' Theorem}

Let $Z$ be a compact metric space with a continuous left $G$-action. A measurable function $\mathcal{C}:G\times Z \to \GL(m,\bbR)$ is called a \emph{linear cocycle} if 
\begin{equation*}
    \mathcal{C}(gh,z) = \mathcal{C}(g,hz)\mathcal{C}(h,z)
\end{equation*}
for all $g,h\in G$ and almost every $z\in Z$.

Then $\mathcal{C}$ defines an action of $G$ by vector bundle automorphisms on the trivial bundle $\mathcal{E}:=Z\times \bbR^m$ given by $g\cdot (z,v):= (gz,\mathcal{C}(g,z)v)$. This clearly projects to the $G$-action on $Z$. We will always assume that our cocycle is \emph{bounded}; that is for every compact $L\subset G$ we have
\begin{equation*}
    \sup_{(g,z)\in L\times Z}\|\mathcal{C}(g,z)\| < \infty.
\end{equation*}
Note in particular that this holds for our cocycle $\Dcal$. The following is a special case of the high-rank Oseledets Multiplicative Ergodic Theorem, found in {\cite[Theorem 2.4]{brown_smooth_2023}}.

\begin{theo}\label{theo:Oseledets}
    Consider $H \cong \bbZ^r$ with a norm $|\cdot|$, and $Z$ a compact metric space with a left $H$-action. Let $\mu$ be an $H$-invariant and $H$-ergodic probability measure, and $\mathcal{C}:H\times Z \to \GL_m(\bbR)$ a bounded linear cocycle over this action. For each $z\in Z$ let $E(z) \cong \bbR^m$ be the fiber of $Z\times \bbR^m \to Z$ over $z$. Then there are
    \begin{enumerate}[label = {(\roman*)}]
        \item an $H$-invariant subset $\Lambda_0\subset Z$ with $\mu(\Lambda_0) = 1$;
        \item linear functionals $\lambda_i:H \to \bbR$ for $1 \leq i \leq p$ for some $1\leq p\leq m$, called \textbf{Lyapunov functionals};
        \item for every $z\in \Lambda_0$ a splitting $E(z) = \bigoplus_{i=1}^p E_i(z)$ into families of mutually transverse sub-bundles that vary measurably in $z$;
    \end{enumerate}
    such that
    \begin{enumerate}[label = {(\alph*)}]
        \item $\mathcal{C}(h,z)E_i(z) = E_i(hz)$ for every $z\in \Lambda_0$, and
        \item For all $z\in \Lambda_0$ and $v\in E_i(z)\setminus\{0\}$, 
        $$\lim_{|h|\to \infty}\frac{\log|\mathcal{C}(h,z)(v)|-\lambda_i(h)}{|h|} = 0.$$
    \end{enumerate}
    We denote these Lyapunov exponents by $\lambda_i(\cdot,\mu;\Ccal):H \to \bbR$ and let $d_i = \dim E_i$.
\end{theo}

\begin{rem}
    In particular (b) implies the standard result that for any $h\in H$ and $v\in E_i(z)\setminus \{0\}$,
    \begin{equation}\label{eq:expansion}
        \lim_{k\to \pm\infty}\frac{\log|\mathcal{C}(h^k,z)(v)|}{k} = \lambda_i(h).
    \end{equation}
\end{rem}

If $\mu$ is $H$-invariant but not necessarily $H$-ergodic, then Theorem~\ref{theo:Oseledets} holds on each $H$-ergodic component of $\mu$. Even more is true; the data in Theorem~\ref{theo:Oseledets}, including the number of exponents $p(z)$, the subspaces $E_i(z)$, and the linear functionals $\lambda_i(\cdot,\mu,z;\Ccal) :H\to \bbR$ vary measurably in $z$, see \cite[section 3.6.1]{BarreiraPesin2007}. In our case, we will use Lyapunov functionals for the cocycle $\Dcal:A\times M^\alpha \to \GL(\dim M, \bbR)$, and often decompose a vector $v\in T_yM$ as $v = (v_i)$ where $v_i \in E_i(z)$ without comment. We will need the following easy corollary of Theorem~\ref{theo:Oseledets}.

\begin{cor}
    \label{cor:sum_of_lyapunovs_as_limit}
    Let $H$, $Z$, $\mu$, $\Ccal$, and $\lambda_i$ be as in Theorem~\ref{theo:Oseledets}. For a linear operator $T:\bbR^m \to \bbR^m$, let $s_i(T)$ denote its singular values. Then for every $h\in H\setminus\{e\}$, we have that
    \begin{equation*}
        \frac{1}{N} \int_Z \sum_{i=1}^m \max\{0, \log s_i(\Ccal(h^N,z))\}\, d\mu \longrightarrow\sum_{\lambda_i(h)>0}d_i\lambda_i(h)
    \end{equation*}
    as $N\to \infty$.
\end{cor}

\subsubsection{Top Lyapunov exponent}

For a particular $a\in A\setminus\{e\}$, if $\mu$ is $a$-invariant and $a$-ergodic then in the notation of Theorem~\ref{theo:Oseledets} we consider the fastest rate of expansion, this is $\lambda_+(a,\mu;\mathcal{C}):= \max_i\lambda_i(a)$. However if $\mu$ is $A$-ergodic, then there is no reason for the measure $\mu$ to be $a$-ergodic, so we define the \emph{average top Lyapunov exponent}
\begin{equation}
    \lambda_+(a,\mu;\mathcal{C}) := \lim_n \frac{1}{n}\int_Z \log \|\mathcal{C}(a^n,z)\|_{\operatorname{op}}\, d\mu = \inf_n \frac{1}{n}\int_Z \log \|\mathcal{C}(a^n,z)\|_{\operatorname{op}}\, d\mu, \label{eq:average_top_lyap}
\end{equation}
where we used Fekete's Lemma in the second equality. We note that if $\mu$ is in fact $a$-ergodic then by the Kingman subadditive ergodic theorem we have a.e. pointwise convergence of $\frac{1}{n}\log\|\mathcal{C}(a^n,x)\|_{\operatorname{op}}$ to $\lambda_+(a,\mu,\mathcal{C})$ as $n\to \infty$, recovering part of \eqref{eq:expansion}.

From the definition \eqref{eq:average_top_lyap} it is clear that if $\mathcal{C}(a^n,\cdot)$ is continuous for all $n >0$ then $\mu \mapsto \lambda_+(a,\mu;\mathcal{C})$ is upper semicontinuous on the space of $a$-invariant Borel probability measures, equipped with the weak-$*$ topology. If $\mu$ is not assumed to be $A$-ergodic either, we let $\lambda_+(a,\mu,z;\Ccal)$ denote the average top Lyapunov exponent for the $A$-ergodic component of $\mu$ through $z$.

\subsubsection{Lyapunov norms}
\label{sect:Lyapunov_norms}

We focus on the cocycle $\Dcal:A\times M^\alpha \to \GL_m(\bbR)$. The Lyapunov exponents capture the asymptotic behaviour under the action of $A$, however we often want to conclude something concrete after a finite number of steps. To do this we define a suitable family of norms on the tangent spaces of $M$. This is standard and so we will not include proofs, see for example \cite{BarreiraPesin2007}. Recall that our manifold $M$ comes equipped with a background Riemannian metric $\eta$, we denote the induced norm on any tangent space $T_yM$ by $|\cdot|_\eta$.

\begin{lem}[Lyapunov Norms]
\label{lem:Lyapunov_norms}
    Let $\mu$ be an $A$-invariant, $A$-ergodic probability measure on $M^\alpha$, and let $\delta >0$. Then there is a measurable family of norms $\|\cdot\|_{z,i}$ on $E_i(z)$ defined almost everywhere, such that for every $a\in A$, almost every $z\in M^\alpha$, and all $v\in E(z)$, we have
    \begin{equation*}
        e^{\lambda_i(a)-\delta|a|_1}\|v_i\|_{z,i} \leq \|(\mathcal{D}_{z}a)v_i\|_{az,i} \leq e^{\lambda_i(a) + \delta|a|_1}\|v_i\|_{z,i}.
    \end{equation*}
    If we set $\|v\|_z := \max_i\|v_i\|_{z,i}$ and let $B(z) = \max\{1,\sup_{|v|_\eta = 1}\|v\|_z\}$ then $\frac{1}{\dim M}|v|_\eta \leq \|v\|_z \leq B(z)|v|_\eta$. Furthermore, for every $\varepsilon >0$ there is a measurable function $C_\varepsilon(z)$ such that for every $a\in A$,
    \begin{equation*}
        B(az) \leq C_\varepsilon(z)e^{\varepsilon |a|_1}.
    \end{equation*}
\end{lem}

So the norms $\|\cdot\|_{z,i}$ ensure that up to error $\delta$, for every $a\in A$ the derivative of the diffeomorphism $\gamma_x(a)$ acts on $E_i(z)$ as multiplication by $e^{\lambda_i(a)}$. The price we pay for this is that the new norms may be unbounded relative to the background norm $|\cdot|_\eta$, this is captured by $B$; but this explosion is controlled along each $A$-orbit. These norms, like the bundles $E_i$, are defined almost everywhere; this is assumed in every statement involving them, and will not always be explicitly mentioned.

It will be convenient for us to consider trivialisations of diffeomorphisms, rather than their first derivatives. That is, for any $a\in A$, define the \emph{locally trivialised map} $f_{a,z}:T_{y}M \to T_{\alpha(\gamma_x(a))y}M$ to be
\begin{equation*}
    f_{a,z}(v) := \Exp_{\alpha(\gamma_x(a))y}^{-1}(\alpha(\gamma_x(a))\Exp_y(v)),
\end{equation*}
where $\Exp_y:T_yM \to M$ denotes the Riemannian exponential map associated to $\eta$. The following Lemma is essentially the Taylor expansion, here we assume that our action is by $C^{1+\tau}$-diffeomorphisms for some $\tau>0$.

\begin{lem}[Trivialisations]
\label{lem:trivialisation}
    Fix some $\kappa > 0$ and a finite set $F\subset A$. Then there is a $C>0$ such that for every $a\in F$ and every $\|w\|_z \leq CB(az)^{-1/\tau}$, we have that 
    \begin{equation*}
        \|f_{a,z}(w) - \mathcal{D}_za(w)\|_{az} \leq \kappa \|w\|_z.
    \end{equation*}
\end{lem}
\noindent The following is easily deduced from Lemmas~\ref{lem:Lyapunov_norms}~and~\ref{lem:trivialisation}.

\begin{cor}
\label{cor:Lyapunov_for_trivialisaiton}
    Fix some $\kappa > 0$, $\delta>0$, and a finite set $F\subset A$. Then there is a $C>0$ such that for every $a\in F$ and every $\|w\|_z \leq CB(az)^{-1/\tau}$ (where defined), we have for every $i$ that
    \begin{equation}
    \label{eq:trivialisation_Lyapunov_norm}
        \|(f_{a,z}(w))_i\|_{az,i} \leq e^{\lambda_i(a) + \delta |a|_1}\|w_i\|_{z,i} + \kappa \|w\|_z.
    \end{equation}
\end{cor}

We want to be able to use Corollary~\ref{cor:Lyapunov_for_trivialisaiton} uniformly for large pieces of an orbit under some $b\in A$. To do this, we construct a suitable partition of $M^\alpha$.

\begin{lem}
\label{lem:suitable_partition}
    Fix some element $b\in A$, a finite set $F\subset A$, and two constants $C>0$ and $B_0 \geq 1$. Let $K_0 = \{z: B(z) \leq B_0\}$. Then there is a countable partition $\mathcal{P} = \mathcal{P}_{b,F}$ of $M^\alpha$ with $H_\mu(\mathcal{P})<\infty $ such that for almost every $z = (x,y) \in K_0$, every pair of integers $N_0,N_1\geq 0$, every $z' = (x',y') \in [z]_{\Pcal^{N_1}_{N_0}(b)}$, every $-N_0 \leq k \leq N_1$, and every $a\in F$ that
    \begin{equation*}
        \|f_{b^k,z}(w)\|_{b^kz} \leq \min\{1,CB(ab^kz)^{-1/\tau}\},
    \end{equation*}
    where $w = \Exp_{y}^{-1}(y')$.
\end{lem}

\noindent For a Lipschitz map $f:M\to M$, let $\operatorname{Lip}(f)$ be its Lipschitz constant.

\begin{proof}
    Assume that $\mu(K_0) > 0$, otherwise we are done. We can choose some constant $L \geq 2$ such that
    \begin{equation*}
        \operatorname{Lip}(\alpha(\gamma_x(b^{\pm 1}))) \leq L \text{ and } B(gz) \leq LB(z) 
    \end{equation*}
    for $g \in F \cup \{b,b^{-1}\}$ and almost every $z \in M^\alpha$. Here we use that only finitely many diffeomorphisms appear as $\alpha(\gamma_x(b^{\pm 1}))$.

    For almost every $z\in K_0$, let $R_\pm(z)$ be its first return time to $K_0$ under $b^{\pm 1}$. Let $K_n = \{z \in K_0 : \max\{R_+(z),R_-(z)\} = n\}$, so that $\{K_n\}$ forms a partition of $K_0$, by Kac's Lemma it has finite entropy. Fix some small $\varepsilon >0$, to be specified later, and for each $n$ let $\mathcal{Q}_n'$ be a finite partition of $M$ with mesh at most $\rho_n = \varepsilon L^{-(2+1/\tau)n}$, having $e^{O(n)}$-many elements, and pull it back to $M^\alpha$ to get a partition $\Qcal_n$ of $M^\alpha$.
    
     Consider the finite partition $\mathcal{X}_b$ of $X$, into atoms on which the pair $\{\alpha(\gamma_x(b)),\alpha(\gamma_x(b^{- 1}))\}$ is constant. Define the partition $\Pcal$ of $M^\alpha$ such that the atoms are
     \begin{equation*}
         [z]_\Pcal = K_n \cap \pi^{-1}([\pi(z)]_{\mathcal{X}_b}) \cap [z]_{\Qcal_n}
     \end{equation*}
     if $z\in K_0$, and $[z]_{\Pcal} = (M^\alpha \setminus K_0) \cap \pi^{-1}([\pi(z)]_{\mathcal{X}_b})$ otherwise. It is easy to see that this partition has finite entropy, we need to check the remaining properties.
     
    Write now $b^iz =: (x_i,y_i)$, and similarly for $b^iz'$. By our choice of $\mathcal{X}_b$, for every $-N_0 \leq i \leq N_1$ we have that $\alpha(\gamma_{x_i}(b^{\pm 1})) = \alpha(\gamma_{x_i'}(b^{\pm 1}))$. Now fix some $-N_0 \leq k \leq N_1$, if $k \geq 0$ let $\ell$ be the last visit of $b^iz$ to $K_0$ for $0\leq i \leq k$, and similarly if $k < 0$ let $\ell$ be the first visit of $b^iz$ to $K_0$ for $k \leq i \leq 0$. Let $n$ be such that $b^\ell z \in K_n$, so notice that by definition
    \begin{equation*}
        |k-\ell| \leq \max\{R_+(b^\ell z), R_-(b^\ell z)\} = n
    \end{equation*}
    Also, by our definition of $\Pcal$ we have that $d_M(y_\ell,y_\ell') \leq \rho_n$, where $d_M$ denotes the metric on $M$ induced by the background Riemannian metric $\eta$. Hence
     \begin{equation*}
         d_M(y_k,y_k') \leq L^{|k-\ell|}\rho_n \leq \varepsilon L^{-(1+1/\tau)n}.
     \end{equation*}
     Suppose that $\varepsilon$ is smaller than the injectivity radius of $M$, so that $|f_{b^k,z}(w)|_\eta = d_M(y_k,y_k')$. Since $b^\ell z \in K_0$, we have that $B(b^\ell z) \leq B_0$, and so $B(b^kz) \leq B_0L^{n}$ and $B(ab^kz) \leq B_0L^{n+1}$ for every $a\in F$. Consequently we calculate
     \begin{equation*}
         \|f_{b^k,z}(w)\|_{b^kz} \leq B(b^kz)|f_{b^k,z}(w)|_\eta \leq \varepsilon B_0L^{-n/\tau},
     \end{equation*}
     and so
     \begin{equation*}
         \|f_{b^k,z}(w)\|_{b^kz}B(ab^kz)^{1/\tau} \leq \varepsilon B_0 (LB_0)^{1/\tau}.
     \end{equation*}
      We can choose $\varepsilon$ small enough so that both $\varepsilon B_0 \leq 1$ and $\varepsilon B_0(LB_0)^{1/\tau} \leq C$, this completes the proof.
\end{proof}

    \section{The root estimate}
\label{sect:root_estimate}

\noindent In this section we prove Theorem~\ref{theo:root_estimate_imprecise}. Let $\bbG$ be a connected almost simple group defined over $k$, of $k$-rank $r \geq 2$. Let $T = A \times T_c$ be its maximal $k$-split torus, where $A \cong \bbZ^r$. Let $G = \bbG(k)$ and $\Gamma \leq G $ a lattice. Suppose that we have an action $\alpha:\Gamma \to \Diff^1(M)$. Let $\mu$ be an $A$-invariant, $A$-ergodic Haar lift, and $\beta\in \Sigma(G,T,k)$ such that $U_\beta =: U \cong k$ is one-dimensional over $k$. For $t\in k$, we write $u(t) = u_\beta(t)$. Suppose that $\mu$ is not $U$-invariant. 

\begin{rem}
    Notice that we make no assumptions on $\dim M$. The requirement that $U_\beta$ is one-dimensional is also strictly speaking unnecessary, but simplifies our notation.
\end{rem}

\subsection{Ergodic decomposition in isometric directions}
\label{sect:isometric_ergodic_decomp}

Choose a non-trivial $b\in A\setminus \{e\}$ such that $\beta(b) = 0$, this exists since $\beta:A \to \bbR$ is defined over $\bbZ$, and that $G$ has $k$-rank $\geq 2$. In particular, we have that $b \in C_G(U)\cap A$. Let $\{\mu^b_z\}$ be the decomposition of $\mu$ into $b$-ergodic components, this is defined for $\mu$-almost every $z\in M^\alpha$. By the uniqueness of the ergodic decomposition and the fact that $m_X$ is $b$-ergodic, we have that $\pi_*(\mu_z^b) = m_X$ almost everywhere. Let $\mathcal{E}_b$ be the $\sigma$-algebra of $b$-invariant sets, so on each atom of $\mathcal{E}_b$ the $\{\mu^b_z\}$ are almost everywhere constant.

Consider also the measure
\begin{equation*}
    e_b(z) = \lim_{N\to \infty}\frac{1}{N}\sum_{j=0}^{N-1}\delta_{b^jz},
\end{equation*}
by the Birkhoff Pointwise Ergodic Theorem (e.g. \cite[Theorem~2.30]{EinsiedlerWard2011}) this limit exists almost everywhere, and is equal to $\mu_z^b$. Notice that if $g$ commutes with $b$ we have that
\begin{equation*}
    e_b(gz) = g_*e_b(z)
\end{equation*}
almost everywhere. Here the pushforward is understood to be under the $g$-action on $M^\alpha$. This in particular applies to both $g\in A$ and $g\in U$. Notice that if $\mu$ were $U$-invariant, then by the uniqueness of the ergodic decomposition we would have almost everywhere that for any $t\in k$, $e_b(u(t)z) = u(t)_*e_b(z)$. So it is natural to consider the following group, defined for almost every $z$.
\begin{equation*}
    L_z:=\{t\in k:e_b(z) = u(t)_*e_b(z)\}.
\end{equation*}

$L_z$ is a closed subgroup of $k$, we collect some other useful facts about $L_z$. Let $h(z) = \dim_{\bbQ_p}\langle L_z\rangle_{\bbQ_p}$. That is, the dimension of the $\bbQ_p$-sub-vector space spanned by $L_z$, the map $z \mapsto h(z)$ is measurable.

\begin{lem}
    The dimension $h(z)$ is almost everywhere constant.
\end{lem}

\begin{proof}
    Notice that for any $a\in A$ we have that $au(L_z)a^{-1} = u(L_{az})$ almost everywhere, and hence $L_{az}= \chi_\beta(a)L_z$. This doesn't change the dimension of the $\bbQ_p$-span, so $h(z)$ is $A$-invariant. By $A$-ergodicity of $\mu$ therefore it is almost everywhere constant.
\end{proof}
\noindent Let $h$ be this constant dimension. In fact, we have that $L_z$ itself is $\bbQ_p$-sub-vector space of $k$ of dimension $h$.

\begin{lem}
\label{lem:stabiliser_is_subspace}
    For almost every $z$, we have that 
    \begin{equation*}
        L_z = \langle L_z\rangle_{\bbQ_p}.
    \end{equation*}
\end{lem}

\begin{proof}
    Choose any $\bbQ_p$-basis $\{v_i\}$ of $\langle L_z \rangle_{\bbQ_p}$ contained in $L_z$. Since $L_z$ is closed, it contains the $\bbZ_p$-span of the $\{v_i\}$, and so contains an open neighbourhood of $0$ in $\langle L_z \rangle_{\bbQ_p}$. Let $C$ be the set of $z$ on which $L_z \neq \langle L_z \rangle_{\bbQ_p}$. On $C$, we can define the integer $$\ell(z) := \min \{j\in \bbZ:\langle L_z \rangle_{\bbQ_p} \cap \varpi^j\mathcal{O}_k \subset L_z\}.$$
    The number $\ell(z)$ gives a well-defined measurable function $\ell:C \to \bbZ$, which almost everywhere satisfies $\ell(az) = \ell(z) + \nu_k(\chi_\beta(a))$ for any $a\in A$. Hence by choosing some $a\in A$ with $\beta(a) \neq 0$, we see that $\ell_*(\mu|_C)$ is a measure on $\bbZ$ that is invariant under a non-trivial translation. So it must be the zero measure and we get that $\mu(C)=0$.
\end{proof}

We now have a criterion for invariance under $U$ in terms of $h$. Recall that we defined $d_k := [k:\bbQ_p]$.

\begin{cor}
    If we have that $h = d_k$ then $\mu$ is $U$-invariant.
\end{cor}

\subsection{Root entropy bound}

We are now ready to state the full version of Theorem~\ref{theo:root_estimate_imprecise}. Let $\mathcal{F} = \pi^{-1}(\mathcal{B}_X)$ be the \emph{fiber partition} of $M^\alpha$ over $X$. Under our standard identification $M^\alpha \cong X\times M$, each atom of $\mathcal{F}$ is of the form $\{x\} \times M$. For any $\mu$ we use the notation introduced in section~\ref{sect:isometric_ergodic_decomp}.

\begin{theo}
\label{theo:root_estimate}
    Let $G$, $\Gamma$, $\alpha$, $\mu$, and $\beta$ be as in the beginning of Section~\ref{sect:root_estimate}, in particular $\mu$ is not $U = U_\beta$-invariant. Then for every $a\in A$ with $\beta(a) > 0$ we have that
    \begin{equation}
    \label{eq:root_entropy_comparison}
        \left(1-\frac{h}{d_k}\right)\beta(a) + \ent{a}{\mathcal{F}\vee\mathcal{E}_b} \leq \sum_{\lambda_i(a)>0} d_i \lambda_i(a).
    \end{equation}
\end{theo}

\noindent The remainder of this section is devoted to a proof of Theorem~\ref{theo:root_estimate}.

\subsection{Base entropy}
\label{sect:base_entropy}

Fix now an element $a\in A$ with $\beta(a) > 0$, so that in particular it expands $U$. Let $\theta = \chi_\beta(a)$, and fix some  $W = \varpi^r\mathcal{O}_k \leq k$ small enough so that $u(W) \subset K$. 

For any $j\geq 0$, consider the partition $\Fcal'_j$ on $M^\alpha$ given by pulling back the Borel $\sigma$-algebra on $u(\theta^{-j}W)\backslash G/\Gamma$. Notice that $\Fcal'_j = a^{-j}\Fcal_0'$, and that the atoms are
\begin{equation*}
    [z]_{\Fcal_j'} := \{z'\in \pi^{-1}(u(\theta^{-j}W)\pi(z))\}.
\end{equation*}
Notice also that we have that  
\begin{equation*}
    [z]_{\Fcal} = \bigcap_{j\geq 0} [z]_{\Fcal_j'} = \{z':\pi(z) = \pi(z')\}.
\end{equation*}
It will be convenient for us to work with the partitions $\Fcal_j := \Fcal_j'\vee \Ecal_b$. The following follows immediately since almost every $e_b(z)$ projects to Haar.

\begin{lem}
    \label{prop:counting_full_base_entropy}
    For any $j \geq 0$ we have that
    \begin{equation*}
        \Ent{\Fcal_j}{\Fcal_0} = j\beta(a).
    \end{equation*}
\end{lem}

The partition $\Fcal$ corresponds to knowing perfect information about the base and know nothing about the fibers. We consider also the `orthogonal' partition $\Bcal$, where we have perfect information about the fibers and know nothing about the base. So the atoms of $\Bcal$ are
\begin{equation*}
    [z]_{\Bcal} := \{z' = (x',y') : y'=y\}.
\end{equation*}
We stress that in contrast to $\Fcal$ this partition is not canonical, and depends on our choice of identification $M^\alpha \cong X\times M$ (via the section $s:X\to G$). However once we fix such an identification this is well-defined, and we assume this implicitly throughout. We can determine how much information is gained by measuring the base orbit under $a$, given perfect information in the fiber.

\begin{prop}
    \label{prop:counting_base_entropy_relative_to_fibers}
    We have that
    \begin{equation*}
    \Ent{\Fcal_j}{\Fcal_0\vee \Bcal}  = \frac{h}{d_k}j\beta(a). 
    \end{equation*}
\end{prop}

\begin{rem}
\label{rem:base_entropy_given_fiber_is_0}
    It is instructive to understand Proposition~\ref{prop:counting_base_entropy_relative_to_fibers} in the case $h=0$ (for example if $k = \bbQ_p$ and $\mu$ is not $U$-invariant). Take a generic $z$ and some $z' \in [z]_{\Fcal_0 \vee \Bcal}$. Then we know that:
    \begin{enumerate}[label = {(\roman*)}]
        \item $e_b(z) = e_b(z')$ (coming from the same $\Ecal_b$-atom),
        \item $y = y'$ (coming from the same $\Bcal$-atom), and
        \item $\pi(z') = u(t)\pi(z)$ for some $t\in W$ (coming from the same $\Fcal_0$-atom).
    \end{enumerate}
    Since $u(t) \in K$ (by assumption on $W$) we have that the action of $u(t)$ on $X\times M$ is just left-multiplication in the $X$-coordinate. So in fact we see that $z' = u(t)z$, and thus
    \begin{equation*}
        e_b(z) = e_b(z') = u(t)_*e_b(z).
    \end{equation*}
    Hence $t\in L_z$, so $t = 0$ and $z = z'$. So in this case, the $\Fcal_j$-atom is almost everywhere uniquely determined for any $j$, and so $\Ent{\Fcal_j}{\Fcal_0 \vee \Bcal} = 0$.
\end{rem}

\begin{proof}[Proof of Proposition~\ref{prop:counting_base_entropy_relative_to_fibers}]
    Fix a typical $b$-ergodic component $\nu$ of $\mu$, and let $L=L_z$ for $\nu$-almost every $z$. As in Remark~\ref{rem:base_entropy_given_fiber_is_0}, for $\nu$-almost every $z$, the atom $[z]_{\Fcal_0\vee\Bcal}$ is contained (modulo null sets) in $u(L\cap W)z$. Conversely, $u(L\cap W)$ preserves $\nu$ and fixes each atom of $\mathcal F'_0\vee\mathcal B$. Hence, by uniqueness of disintegration, the conditional measures of $\nu$ with respect to $\mathcal F'_0\vee\mathcal B$ are Haar probability measures on the corresponding \(u(L\cap W)\)-orbits. Since we set $\Fcal_0 = \Fcal_0' \vee \Ecal_b$, these are precisely the conditional measures of \(\mu\) with respect to $\Fcal_0\vee\Bcal$. Hence, since $K$ acts freely on $X$, we have that
   \begin{equation*}
       \Ent{\Fcal_j}{\Fcal_0 \vee \Bcal} = \int_{M^\alpha}\log ([L_z\cap W:L_z\cap \theta^{-j}W])\, d\mu(z).
   \end{equation*}
   Let $r = \nu_k(p)$ and $s = -j\nu_k(\theta)$, so that $\theta^{-rj}W = p^sW$. By Lemma~\ref{lem:stabiliser_is_subspace}, $L_z\cap W$ is almost everywhere a $\bbZ_p$-lattice of rank $h$ in $L_z$, and hence
    \begin{align*}
        r\int_{M^\alpha}\log ([L_z\cap W:L_z\cap \theta^{-j}W])\, d\mu(z) & = \int_{M^\alpha}\log ([L_z\cap W:L_z\cap \theta^{-rj}W])\, d\mu(z) \\
        & = \int_{M^\alpha}\log ([L_z\cap W:p^s(L_z\cap W)])\, d\mu(z) \\
        & = sh\log p \\
        & = \frac{h}{d_k}rj\beta(a),
    \end{align*}
    where we used that $|p|_k = p^{-d_k}$. Dividing by $r$ completes the proof.
\end{proof}

By Proposition~\ref{prop:monotonicity_and_continuity}~(d) we have the following easy corollary. 

\begin{cor}
    Let $\Pcal_N$ be a nested sequence of finite measurable partitions of $M^\alpha$ such that $\Pcal_N \nearrow \Bcal$.
    Then for any $j\geq 1$ we have that
    \begin{equation*}
    \Ent{\Fcal_j}{\Fcal_0\vee \Pcal_N} \longrightarrow \frac{h}{d_k}j\beta(a).
    \end{equation*}
\end{cor}

\subsection{The entropy bound}

We are now ready to prove Theorem~\ref{theo:root_estimate}. To do this we wish to understand, for suitable partitions $\Pcal$ of $M^\alpha$, the quantity 
\begin{equation*}
    \ent{a,\Pcal}{\Fcal\vee\Ecal_b} = \lim_{N\to \infty}\frac{1}{N} \Ent{\Pcal_0^{N-1}(a)}{\Fcal\vee\Ecal_b}.
\end{equation*}
The proof begins with a single iteration of the join on the right hand side, conditioned on the partition $\Fcal_N$.

\begin{proof}[Proof of Theorem~\ref{theo:root_estimate}]
   Let $\Pcal$ be any finite measurable partition of $M^\alpha$. Fix some $N \geq 1$, and consider $\Ent{a^{-N}\mathcal{P}\vee\Pcal}{\Fcal_N}$. By \eqref{eq:entropy_comparison_in_experiment} we have that
   \begin{equation*}
       \Ent{a^{-N}\Pcal}{\Fcal_N\vee\Pcal}-\Ent{\Pcal}{\Fcal_N\vee a^{-N}\Pcal} = \Ent{a^{-N}\Pcal}{\Fcal_N} - \Ent{\Pcal}{\Fcal_N}.
   \end{equation*}
   Notice that since $\mu$ is $a$-invariant we can rewrite
   \begin{align*}
       \Ent{a^{-N}\Pcal}{\Fcal_N} - \Ent{\Pcal}{\Fcal_N} & =  \Ent{\Pcal}{\Fcal_0} - \Ent{\Pcal}{\Fcal_N} \\
       & = \Ent{\Fcal_N}{\Fcal_0} - \Ent{\Fcal_N}{\Fcal_0\vee \Pcal},
   \end{align*}
   where in the second line we used \eqref{eq:entropy_comparison_in_conditioning} and the fact that $\Fcal_0 \prec \Fcal_N$. Hence we have that
   \begin{equation}
       \label{eq:three_key_terms}
       (\Ent{\Fcal_N}{\Fcal_0} - \Ent{\Fcal_N}{\Fcal_0\vee \Pcal}) + \Ent{\Pcal}{\Fcal_N\vee a^{-N}\Pcal} = \Ent{a^{-N}\Pcal}{\Fcal_N\vee\Pcal}.
   \end{equation}
    The right-hand side captures the information gained after applying $a^N$ in the fiber, this will correspond to the right-hand side of \eqref{eq:root_entropy_comparison}. The two first terms on the left side measure the entropy in the base, and the remaining term will capture the entropy of $a$, conditioned on $\Fcal \vee \Ecal_b $. To conclude this, we will consider two partitions on $M$ that we will pull back to $M^\alpha$. For the first, let $\delta>0$, let $M_\delta$ be a maximal $\delta$-separated set in $M$, and let $\Pcal_\delta'$ be the corresponding Voronoi tessellation of $M$. Let $\Pcal_\delta$ be its pull-back to $M^\alpha$, so $\Pcal_\delta$ is equivalent to  $\{\emptyset, X\}\times \Pcal_\delta'$.

   By the standard covering argument in the proof of the Margulis-Ruelle inequality (see for example \cite[\S~4.7.2]{Sar23}, or \cite[Theorem~1]{BahnmullerBogenschutz1995}), for sufficiently small $\delta>0$ depending on $a$ and $N$, we have that
    \begin{equation*}
        \Ent{a^{-N}\Pcal_\delta}{\Fcal_N\vee\Pcal_\delta} \leq \log C_M + \int_{M^\alpha} \sum_{i=1}^m\max\{0,\log(s_i(\mathcal{D}_za^N))\}\, d\mu(z)
    \end{equation*}
    Here $C_M$ depends only on $M$, $m=\dim M$, and we used the fact that only finitely many diffeomorphisms $\alpha(\gamma_x(a^N))$ can occur for fixed $a$ and $N$. Similarly choose a nested, increasing family of finite measurable partitions $\Qcal_j'$ of $M$ such that $\operatorname{mesh}(\Qcal_j')\to 0$, and such that the boundaries of the elements of $\Qcal_j = \{\emptyset, X\}\times \Qcal_j'$ have $\mu$-measure 0 (constructing such a $\Qcal_j$ is standard, see for example \cite{Pisa}). Notice that by \eqref{eq:changing_conditioning_entropy} we have that
    \begin{equation*}
        \Ent{\Fcal_N}{\Fcal_0} - \Ent{\Fcal_N}{\Fcal_0\vee \Qcal_j} \leq \Ent{\Fcal_N}{\Fcal_0} - \Ent{\Fcal_N}{\Fcal_0\vee \Pcal_\delta} + \Ent{\Qcal_j}{\Pcal_\delta},
    \end{equation*}
    and that since $\Fcal_N \prec \Fcal \vee \Ecal_b$, by monotonicity
    \begin{equation*}
        \ent{a^N,\Pcal_\delta}{\Fcal \vee \Ecal_b} = \Ent{\Pcal_\delta}{\Fcal \vee \Ecal_b \vee \bigvee_{j\geq 1}a^{-Nj}\Pcal_\delta} \leq \Ent{\Pcal_\delta}{\Fcal_N \vee a^{-N}\Pcal_\delta}.
    \end{equation*}
    Hence by combining with \eqref{eq:changing_experiment_entropy} we have that
    \begin{equation*}
        \ent{a^N,\Qcal_j}{\Fcal\vee\Ecal_b} \leq \Ent{\Pcal_\delta}{\Fcal_N \vee a^{-N}\Pcal_\delta} + \Ent{\Qcal_j}{\Pcal_\delta}.
    \end{equation*}
    So starting from \eqref{eq:three_key_terms} applied to $\Pcal_\delta$ and using these comparisons, we obtain
    \begin{align*}
        (\Ent{\Fcal_N}{\Fcal_0} - &\Ent{\Fcal_N}{\Fcal_0\vee \Qcal_j}) + \ent{a^N,\Qcal_j}{\Fcal\vee\Ecal_b} \\ & \leq \log C_M + \int_{M^\alpha} \sum_{i=1}^m\max\{0,\log(s_i(\mathcal{D}_za^N))\}\, d\mu(z) + 2\Ent{\Qcal_j}{\Pcal_\delta}. 
    \end{align*}
    For each fixed $j$ we have that $\Ent{\Qcal_j}{\Pcal_\delta} \to 0$ as $\delta \to 0$. So take $\delta \to 0$ and then $j \to \infty$, so that $\Qcal_j \nearrow \Bcal$, to obtain
    \begin{equation*}
        N\left(1-\frac{h}{d_k}\right)\beta(a) + \ent{a^N}{\Fcal\vee\Ecal_b} \leq \log C_M + \int_{M^\alpha}  \sum_{i=1}^m\max\{0,\log(s_i(\mathcal{D}_za^N))\}\, d\mu(z).
    \end{equation*}
    Since $\ent{a^N}{\Fcal \vee\Ecal_b} = N\ent{a}{\Fcal\vee\Ecal_b}$, dividing by $N$ and taking the limit as $N\to \infty$ gives the result, by Corollary~\ref{cor:sum_of_lyapunovs_as_limit}.
\end{proof}

    \section{Nonresonance implies invariance}
\label{sect:resonance}

In this section we prove Theorem~\ref{theo:resonance_imprecise}. Here we will need slightly higher regularity, so we will make the further assumption that the derivatives of our action are H\"{o}lder continuous. We recall, for any measure $\mu$ on $M^\alpha$, the notation in Section~\ref{sect:isometric_ergodic_decomp}, in particular $b$ is an element that centralises $U_\beta$, and $h$ is the $\bbQ_p$-dimension of the stabiliser in $U_\beta$ of a generic $b$-ergodic component of $\mu$. We assume further that $b$ is such that $\lambda_i(b) = 0$ if and only if $\lambda_i \in \bbR \beta$, this is always possible by choosing a generic $b \in \ker \beta$.

We now state the main result, of which Theorem~\ref{theo:resonance_imprecise} is a special case. Recall from the introduction that a root $\beta \in \Sigma$ is \emph{nonresonant} if there is no fiber Lyapunov exponent $\lambda_i(\cdot,\mu;\Dcal)$ such that $\lambda_i = c_i\beta$, for some $c_i>0$.

\begin{theo}[Nonresonance implies invariance]
\label{theo:resonance}
    Let $G$, $\Gamma$, $\alpha$, $\mu$, and $\beta$ be as in the beginning of Section~\ref{sect:root_estimate}. Suppose further that there is some $\tau>0$ such that in fact the action is $\alpha:\Gamma \to \Diff^{1+\tau}(M)$. Then for every $a\in A$ with $\beta(a) > 0$ we have that
    \begin{equation}
    \label{eq:resonance_inequality}
        \left(1-\frac{h}{d_k}\right)\beta(a)  \leq \sum_{\lambda_i = c_i\beta, c_i > 0} d_i \lambda_i(a) =: \Lambda_\beta(a). 
    \end{equation}
    In particular, if $\beta$ is nonresonant then $\mu$ is $U_\beta$-invariant.
\end{theo}

Before we prove Theorem~\ref{theo:resonance}, it is instructive to consider a suitable starting point. Suppose that $h = 0$, then one would want to use Theorem~\ref{theo:root_estimate_imprecise} for the elements $ab^\ell$, where $\beta(b) = 0$, to obtain
\begin{equation*}
    \beta(a)= \beta(ab^\ell) \leq \sum_{i}d_i \max\{0,\lambda_i(ab^\ell)\} = \sum_{i} d_i\max\{0,\lambda_i(a) + \ell\lambda_i(b)\}.
\end{equation*}
If $\lambda_i(b) \neq 0$ we can always arrange for $\lambda_i(a) + \ell\lambda_i(b) <0$, so that it doesn't occur in the sum --- however there is no guarantee that we can do this for all the $\lambda_i$'s simultaneously. 

The idea therefore is to compute the entropy given by one step in a high power of $a$, similar to the Proof of Theorem~\ref{theo:root_estimate}, while conditioning on a large piece of the past and future $b$-orbit; so that for each step we have good control of the directions that $b$ expands and contracts. For a linear map this is an easy calculation; much of the difficulty is in approximating sufficiently well the expansion and contraction in the Lyapunov subspaces, uniformly on large enough sets.

We will now prove Theorem~\ref{theo:resonance}, assuming Lemma~\ref{lem:base_entropy_with_isometric_fiber_partition} and Proposition~\ref{prop:fiber_orbit_given_base}. We establish both later in this section, the latter result is where we will utilise the machinery developed in Section~\ref{sect:Lyapunov_norms}.

\begin{proof}[Proof of Theorem~\ref{theo:resonance}]
 Rewrite $a_0 = a$ and $b_0 = b$. By replacing $b_0$ with $b_0^\ell$ for a large enough $\ell$, we can further assume that $|\lambda_i(b_0)| \geq 4 + |\lambda_i(a_0)|$ whenever $\lambda_i(b_0) \neq 0$. Throughout the proof, the partitions $\Fcal_j$ are defined as in Section~\ref{sect:base_entropy} with respect to $a_0$, and we let $\theta = \chi_\beta(a_0)$.

Fix $0 < \varepsilon <1/8$ and let $\delta = \tau \varepsilon/8$. Fix some $q\geq 1$, and consider the elements $a = a_0^q$ and $b = b_0^q$. Let $N \geq 1$ be some number, which we think of as large. We will use two different partitions, which play different roles. 

For the first, let $\rho_N = e^{-2\varepsilon qN}$ and let $M_N$ be a maximal $\rho_N/2$-separated set in $M$. Then let $\Qcal_N'$ be the corresponding Voronoi tessellation of $M$. There are at most $C_M \rho_N^{-m}$ cells, and a ball of radius $\rho_N$ meets at most $C_M$ of them. Here $m = \dim M$, and $C_M$ is some constant depending only on $M$ (and the background Riemannian metric $\eta$). Pull this partition back to $M^\alpha$ to obtain the partition $\Qcal_N$. This partition will be used to obtain the right hand side of \eqref{eq:resonance_inequality}.

For the second, let $\Pcal$ be some measurable Borel partition of $M^\alpha$ (to be specified later), and let $\Wcal_N =  \mathcal{P}_{2N}^{2N}(b)$. This partition allows us to obtain strong control over the past and future $b$ orbits, and in particular allows us to apply $b$ if $\lambda_i(b) <0$ to contract away these directions, and similarly with $b^{-1}$ if $\lambda_i(b) >0$.
    
For any $j\geq 0$, let $\Dcal_j = \Fcal_{qj}\vee (\Qcal_N)_{0}^{j}(a) \vee \Wcal_N$. Recall that by definition $\Ecal_{b} \prec \Fcal_j$ for all $j \geq 0$, and so we are always dealing with $b$-invariant sets. The quantity we wish to understand is 
    \begin{align}
    \label{eq:future_a_orbit}
        \Ent{\Dcal_{j+1}}{\Dcal_j} & = \Ent{\Fcal_{q(j+1)}\vee a^{-(j+1)}\Qcal_N}{\Dcal_j} \nonumber \\
        & = \Ent{\Fcal_{q(j+1)}}{\Dcal_j} + \Ent{a^{-(j+1)}\Qcal_N}{\Dcal_j\vee \Fcal_{q(j+1)}},
    \end{align}
    where we used \eqref{eq:entropy_additivity}.  Notice that
    \begin{equation*}
        \Ent{\Fcal_{q(j+1)}}{\Dcal_j} \leq \Ent{\Fcal_{q(j+1)}}{\Fcal_{qj}\vee a^{-j}\Qcal_N} = \Ent{\Fcal_q}{\Fcal_0\vee \Qcal_N},
    \end{equation*}
    by monotonicity in the given algebra, and the $a$-invariance of $\mu$. We can sum these contributions up to time $N$. Since the $\Dcal_j \prec \Dcal_{j+1}$, again by using \eqref{eq:entropy_additivity} we have the inequality
    \begin{align}
    \label{eq:upper_bound_for_a_future_entropy}
        \Ent{\Dcal_N}{\Dcal_0} & = \sum_{j=0}^{N-1} \Ent{\Dcal_{j+1}}{\Dcal_j} \nonumber \\
        & \leq N\Ent{\Fcal_q}{\Fcal_0 \vee \Qcal_N} + \sum_{j=0}^{N-1}\Ent{a^{-(j+1)}\Qcal_N}{\Dcal_j\vee \Fcal_{q(j+1)}}.
    \end{align}
    On the other hand, by monotonicity in the measured entropy we have that
    \begin{align}
    \label{eq:lower_bound_for_a_future_entropy}
        \Ent{\Dcal_N}{\Dcal_0} &\geq \Ent{\Fcal_{qN}}{\Dcal_0} \nonumber\\
        & = \Ent{\Fcal_{qN}\vee\Qcal_N}{\Fcal_0\vee \Wcal_N} - \Ent{\Qcal_N}{\Fcal_0\vee \Wcal_N} \nonumber\\
        & \geq \Ent{\Fcal_{qN}}{\Fcal_0\vee \Wcal_N} - (\log C_M + 2m\varepsilon qN).
    \end{align}
    Here, in the second line we used \eqref{eq:entropy_additivity}, and in the third we used that $\Qcal_N$ has at most $C_M\rho_N^{-m}$-atoms, and so $\Ent{\Qcal_N}{\cdot } \leq \log(C_M\rho_N^{-m})$, no matter what the measured algebra is. Combining \eqref{eq:upper_bound_for_a_future_entropy} and \eqref{eq:lower_bound_for_a_future_entropy} therefore gives us
    \begin{equation*}
        \Ent{\Fcal_{qN}}{\Fcal_0\vee \Wcal_N} - N\Ent{\Fcal_q}{\Fcal_0 \vee \Qcal_N} \leq \log C_M + 2m\varepsilon qN  + \sum_{j=0}^{N-1}\Ent{a^{-(j+1)}\Qcal_N}{\Dcal_j\vee \Fcal_{q(j+1)}}.
    \end{equation*}
    In Proposition~\ref{prop:fiber_orbit_given_base}, we will show \eqref{eq:key_estimate}. Applying this, and dividing by $qN$, gives
    \begin{equation*}
     \frac{1}{qN}\Ent{\Fcal_{qN}}{\Fcal_0\vee \Wcal_N} - \frac{1}{q}\Ent{\Fcal_q}{\Fcal_0 \vee \Qcal_N} \leq \Lambda_\beta(a_0) + 2m\varepsilon(1+\log L) + m\delta +  \frac{1}{qN}\log C_M + \frac{C_\varepsilon}{q}.
    \end{equation*}
    We wish to take $N \to \infty$. Firstly, by an argument similar to that in the proof of Theorem~\ref{theo:root_estimate} we have that $\Ent{\Fcal_q}{\Fcal_0 \vee \Qcal_N} \to \frac{h}{d_k}q\beta(a_0)$. Also, by Lemma~\ref{lem:base_entropy_with_isometric_fiber_partition}, we have that $\Ent{\Fcal_{qN}}{\Fcal_0\vee \Wcal_N} \geq qN\beta(a_0) - o(qN)$. Hence by first taking $N \to \infty$ we obtain
    \begin{equation*}
        \left(1-\frac{h}{d_k}\right)\beta(a_0) \leq \Lambda_\beta(a_0) + 2m\varepsilon(1+\log L) + m\delta + \frac{C_\varepsilon}{q}.
    \end{equation*}
    Letting $q\to \infty$ and then $\varepsilon \to 0$ gives the result.
\end{proof}

\subsection{Base entropy conditioned on $b$-orbits}

The following is an easy verification by combining the standard facts about entropy recalled in Section~\ref{sect:Entropy}, we include the proof for the readers' benefit.

\begin{lem}
    \label{lem:base_entropy_with_isometric_fiber_partition}
    Let $\Pcal$ be a countable measurable partition of $M^\alpha$ with $H_\mu(\Pcal)<\infty$, and let $\Wcal_N = \Pcal_{2N}^{2N}(b)$. Then, for every fixed $q\geq 1$, we have that 
    \begin{equation*}
        \Ent{\Fcal_{qN}}{\Fcal_0\vee \Wcal_N} = qN\beta(a_0) -o(N)
    \end{equation*}
\end{lem}

\begin{proof}
    We first claim that for any $j\geq 0$, we have $\ent{b,\Pcal}{\Fcal_0} = \ent{b,\Pcal}{\Fcal_j}$. Indeed we have that
    \begin{equation*}
        0 \leq \Ent{\Wcal_N}{\Fcal_0} - \Ent{\Wcal_N}{\Fcal_j} \leq \Ent{\Fcal_j}{\Fcal_0} = j\beta(a_0),
    \end{equation*}
    where we used monotonicity of entropy in the given algebra, \eqref{eq:changing_conditioning_entropy}, and then  Lemma~\ref{prop:counting_full_base_entropy}. Dividing by $4N+1$ and taking $N \to \infty$ gives the claim.

    Since $\Fcal_j \nearrow \Fcal \vee \Ecal_b$, by continuity of entropy obtain
    \begin{align}
    \label{eq:same_entropy}
        \ent{b,\Pcal}{\Fcal_0} & = \inf_{j\geq 0}\inf_{n\geq 1}\frac{1}{n}\Ent{\Pcal_0^{n-1}(b)}{\Fcal_j} \nonumber\\
        & = \inf_{n\geq 1}\frac{1}{n}\Ent{\Pcal_0^{n-1}(b)}{\Fcal \vee\Ecal_b} \nonumber\\
        & =  \ent{b,\Pcal}{\Fcal \vee\Ecal_b}.
    \end{align}
    Consequently, using monotonicity in the given algebra twice and \eqref{eq:entropy_comparison_in_conditioning}, we can calculate
    \begin{align*}
        0 & \leq \Ent{\Fcal_{qN}}{\Fcal_0} - \Ent{\Fcal_{qN}}{\Fcal_0\vee \Wcal_N}\\
        & = \Ent{\Wcal_N}{\Fcal_0} - \Ent{\Wcal_N}{\Fcal_{qN}} \\
        & \leq \Ent{\Wcal_N}{\Fcal_0} - \Ent{\Wcal_N}{\Fcal\vee \Ecal_b}.
    \end{align*}
    By \eqref{eq:same_entropy}, if we divide both sides by $4N+1$ we get the same limit as $N \to \infty$. Hence the right hand side is $o(N)$, which gives the result by Lemma~\ref{prop:counting_full_base_entropy}.
\end{proof}

\subsection{The Key Estimate}

We now prove Proposition~\ref{prop:fiber_orbit_given_base}, which is the key estimate. 

\begin{prop}
    \label{prop:fiber_orbit_given_base}
    Let $L > 1$ be an upper bound for the Lipschitz constant of $\{\alpha(\gamma_x(a_0))\}$, recall that this is a finite set. Then there is some constant $C_\varepsilon>0$, which does not depend on $j,N,q$, such that for every sufficiently large $q$, there is a countable partition $\Pcal$ with $H_\mu(\Pcal) < \infty$ such that
    \begin{equation}
    \label{eq:key_estimate}
        \Ent{a^{-(j+1)}\Qcal_N}{\Dcal_j\vee \Fcal_{q(j+1)}} \leq q\Lambda_\beta(a_0) + m\delta q + 2\varepsilon m q \log L + C_\varepsilon 
    \end{equation}
    for every sufficiently large $N$, depending on $q$, and $0 \leq j < N$. 
\end{prop}

To prove this, we want to fix a $\Dcal_j \vee \Fcal_{q(j+1)}$-cell, and bound the number of $a^{-(j+1)}\Qcal_N$-atoms meeting it, this will give an upper bound for the entropy. The important term is the $q\Lambda_\beta(a_0)$, which is what one would expect for example if $a$ were a torus automorphism. By using Corollary~\ref{cor:Lyapunov_for_trivialisaiton}, with the partition $\Pcal$ chosen as in Lemma~\ref{lem:suitable_partition}, we are able to estimate this on a set $K_0$ of large measure.

In particular, for a $z\in K_0$ and some $z' \in [z]_{\Dcal_j \vee \Fcal_{q(j+1)}}$, we will want to compare the fiber coordinates of $a^{j+1}z$ and $a^{j+1}z'$. To do this we will consider multiple points in the $\langle a,b\rangle$-orbit of $z$ and $z'$, since we have a lot of control of the $b$-orbit coming from $\Wcal_N$.

\begin{proof}
    For a generic $z\in M^\alpha$, let $\hat{B}(z) := \sup_{r,s\in \bbZ}B(a_0^rb_0^sz)e^{-\delta(|r|+|s|)}$, by Lemma~\ref{lem:Lyapunov_norms} this is finite almost everywhere. So we can choose some $B_0$ such that $K_0 = \{\hat{B}(z) \leq B_0\}$ satisfies $\mu(K_0) \geq 1-\varepsilon$. Notice that we chose $B_0$ independently of $q$.
    
    We first record the estimates coming from Corollary~\ref{cor:Lyapunov_for_trivialisaiton}, applied to the finite set $F = \{a,ab,ab^{-1},b,b^{-1}\}$, $\kappa = e^{-q}$, and with error $\delta' = \delta/\max\{|a_0|_1,|b_0|_1\}$, for a generic $z\in K_0$. We get some constant $C_q$ such that whenever $\|w\|_z \leq C_qB(gz)^{-1/\tau}$ for every $g\in F$, then
    \begin{equation*}
        \|f_{g,z}(w)_i\|_{gz,i}\leq (e^{\lambda_i(g) + \delta'|g|_1} + e^{-q})\|w\|_z.
    \end{equation*}
    Recall that we picked $b_0$ such that whenever $\lambda_i(b_0) \neq 0$ we have $|\lambda_i(b_0)| \geq 4 + |\lambda_i(a_0)|$. Hence, for sufficiently large $q$ we obtain the following estimates for $\|f_{g,z}(w)_i\|_{gz,i}$, for particular $g$'s.
    \begin{equation}
    \label{eq:next_step_estimates}
        \|f_{g,z}(w)_i\|_{gz,i} \leq  \begin{cases}
            e^{-q/2}\|w\|_z & \lambda_i(b_0) >0, \ g = b^{-1}, ab^{-1}  \\
            e^{-q/2}\|w\|_z & \lambda_i(b_0) <0, \ g = b, ab  \\
            e^{2\delta q}\|w\|_z & \lambda_i(b_0) =0, \ g = b^{\pm 1}  \\
            2e^{q\max\{\lambda_i(a_0),0\}+\delta q}\|w\|_z & \lambda_i(b_0) =0, \ g = a 
        \end{cases}
    \end{equation}
    To see this, for example if $\lambda_i(b_0) >0$ and $g = ab^{-1}$ this comes from Corollary~\ref{cor:Lyapunov_for_trivialisaiton} and the calculation
    \begin{equation*}
        e^{\lambda_i(ab^{-1})+2\delta q} + e^{-q} \leq e^{-4q+2\delta q}+e^{-q} \leq e^{-q/2}.
    \end{equation*}
    We will use the estimates in \eqref{eq:next_step_estimates} repeatedly. Let $\Pcal$ be the partition given by Lemma~\ref{lem:suitable_partition} applied to $b, F, C_q$, and $B_0$, so that the conclusion of the Lemma holds for $\Wcal_N = \Pcal^{2N}_{2N}(b)$. Suppose now that $z\in K_0 \cap a^{-j}K_0$, this is a set of measure $\mu(K_0\cap a^{j}K_0) \geq 1-2\varepsilon$. Fix some $z' \in [z]_{\Dcal_j\vee \Fcal_{q(j+1)}}$, and for each pair of integers $(k,\ell)$ write $a^kb^\ell z =: z_{k,\ell} = (x_{k,\ell},y_{k,\ell})$, and similarly for $z'$. Let $w_{k,\ell} := \Exp_{y_{k,\ell}}^{-1}(y_{k,\ell}')$ be their displacement in the fiber direction.

    Since $z,z'$ belong to the same $\Fcal_{q(j+1)}$-atom, we have that $x' = u(t)x$ for some $t\in \theta^{-q(j+1)}W$, and $x'_{k,\ell} = u(\theta^{qk}t)x_{k,\ell}$ for every $(k,\ell)$. In particular, for $0\leq k\leq j$, the two base points differ by an element of $u(W) \subset K$, and hence the corresponding diffeomorphisms $\alpha(\gamma_{x_{k,\ell}}(g)) = \alpha(\gamma_{x'_{k,\ell}}(g))$ agree for every $g\in F$ and these $k$'s. Thus, for example, $w_{k+1,\ell-1}= f_{ab^{-1},z_{k,\ell}}(w_{k,\ell})$ for $0 \leq k \leq j$.
    
    By applying \eqref{eq:next_step_estimates}, since by our choice of $z$ we have that $a^jz\in K_0$, gives
    \begin{equation*}
        \|(w_{j+1},0)_i\|_{z_{j+1,0},i} \leq \begin{cases}
            e^{-q/2}\|w_{j,1}\|_{z_{j,1}} & \lambda_i(b_0) > 0 \\
            e^{-q/2}\|w_{j,-1}\|_{z_{j,-1}} & \lambda_i(b_0) < 0 \\
            2e^{q\max\{\lambda_i(a_0),0\}+\delta q}\|w_{j,0}\|_{z_{j,0}} & \lambda_i(b_0) = 0. 
        \end{cases}
    \end{equation*}
    By Lemma~\ref{lem:controlled_displacement} below we conclude that
    \begin{equation*}
        \|(w_{j+1,0})_i\|_{z_{j+1,0},i} \leq \begin{cases}
            B_0 \rho_N & \lambda_i(b_0) \neq 0 \\
            2B_0\rho_N e^{q\max\{\lambda_i(a_0),0\}+\delta q} & \lambda_i(b_0) = 0. 
        \end{cases}
    \end{equation*}
    Recall that by Lemma~\ref{lem:Lyapunov_norms} we have almost everywhere that $|v_i|_\eta \leq m \|v_i\|_{z,i}$, where $m = \dim M$ and $\eta$ is the background Riemannian metric, so the above estimates give us an upper bound on the radius of the $d_i$-dimensional $\eta$-balls containing the $(w_{j+1,0})_i$.

    Cover each such ball by balls of radius $\rho_N/4m$. For fixed $q$ and sufficiently large $N$, the Riemannian exponential map is $2$-Lipschitz on the domain we are considering, and every ball of radius $\rho_N$ in $M$ meets at most $C_M$ atoms of $\Qcal_N$. Thus the number of $a^{-(j+1)}\Qcal_N$-atoms meeting our $\Dcal_j \vee \Fcal_{q(j+1)}$-atom is at most
    \begin{equation*}
        C_M B_0^m \exp\left(q\sum_{\lambda_i(b_0)=0}d_i\max\{\lambda_i(a_0),0\}+m\delta q\right) = C_M B_0^me^{q\Lambda_\beta(a_0)+m\delta q}.
    \end{equation*}
    This gives an estimate on a set of $z$'s of measure at least $1-2\varepsilon$. Outside of it, on a bad set of measure at most $2\varepsilon$, we have the crude bound that the image of the $\Dcal_j \vee \Fcal_{q(j+1)}$-atom under $a = a_0^q$ has diameter at most $L^q\rho_N$ in the fiber, and hence meets at most $C_M L^{mq}$ atoms of $\Qcal_N$ (here, we used that the fiber diffeomorphisms under $a^q$ are fixed for each $\Fcal_{q(j+1)}$-atom). Putting these two estimates together gives us that
    \begin{equation*}
        \Ent{a^{-(j+1)}\Qcal_N}{\Dcal_j\vee\Fcal_{q(j+1)}} \leq q\Lambda_\beta(a_0)+m\delta q + \log(C_M B_0^m) + 2\varepsilon(\log C_M + mq\log L).
    \end{equation*}
    Since $B_0$ was chosen independently of $q$, this proves the proposition up to showing Lemma~\ref{lem:controlled_displacement}.
\end{proof}

The final thing we need to show is that if $\|w\|_z$ is small enough to apply the estimates in Corollary~\ref{cor:Lyapunov_for_trivialisaiton}, then so is $\|w_{k,\ell}\|_{k,\ell}$ for $0 \leq k \leq j$ and $k +|\ell| \leq N$. This follows by applying \eqref{eq:next_step_estimates} at each step on this triangle, and inducting on both $k$ and $|\ell|$. This is the content of the following lemma.

\begin{lem}
    \label{lem:controlled_displacement}
    Let $K_0$ be as in the proof of Proposition~\ref{prop:fiber_orbit_given_base} and $z\in K_0 \cap a^{-j} K_0$. Then for all sufficiently large $N$, we have that
     \begin{equation}
     \label{eq:controlled_displacement}
        \|w_{k,\ell}\|_{z_{k,\ell}} \leq B_0e^{\delta q(j-k)}\rho_Ne^{\varepsilon q|\ell|}
     \end{equation}
     whenever $0 \leq k \leq j$ and $k+|\ell| \leq N$. In particular we have that
     \begin{equation*}
         \|w_{j,0}\|_{z_{j,0}} \leq B_0\rho_N \quad  \text{and} \quad \|w_{j,\pm 1}\|_{z_{j,\pm 1}} \leq B_0\rho_Ne^{\varepsilon q}.
     \end{equation*}
\end{lem}

\begin{proof}
    To simplify notation, let $B_{k,\ell} := B_0e^{\delta q(j-k)}\rho_Ne^{\varepsilon q|\ell|}$. Notice first that whenever $0 \leq k \leq j$ and $k+|\ell|\leq N$ we have that
    \begin{equation*}
        B_{k,\ell} \leq B_0e^{-(\varepsilon-\delta)qN}
    \end{equation*}
    and since $z\in K_0$ we also have $B(z_{k,\ell}) \leq B_0 e^{\delta qN}$. Thus whenever $\|w_{k,\ell}\|_{z_{k,\ell}} \leq B_{k,\ell}$ we have that
    \begin{equation*}
        \|w_{k,\ell}\|_{z_{k,\ell}} B(gz_{k,\ell})^{1/\tau} \leq B_0^{1+1/\tau}e^{-(\varepsilon-\delta - \delta/\tau)qN} \leq C_q
    \end{equation*}
    for sufficiently large $N$ and $g\in F$ such that the image also lies in the triangle $k+|\ell |\leq N$. Here is where we justify our earlier choice of $\delta$. Thus we may apply \eqref{eq:next_step_estimates} at every point for which we've already established \eqref{eq:controlled_displacement}.
    
    Since $a^jz\in K_0$, for every $0\leq k\leq j$ we have that
    \begin{equation*}
        B(a^kz) \leq B_0 e^{\delta q(j-k)},
    \end{equation*}
    and since $a^kz$ and $a^kz'$ belong to the same $\Qcal_N$-atom we see that
    \begin{equation*}
        \|w_{k,0}\|_{z_{k,0}} \leq B(a^kz)\rho_N \leq B_{k,0},
    \end{equation*}
    proving \eqref{eq:controlled_displacement} for $\ell = 0$. We claim that it also holds for $k=0$. Assuming this for the time being, we proceed by induction. So suppose that \eqref{eq:controlled_displacement} holds for $k-1$, we prove it for $k$ by induction on $|\ell|$. The $\ell = 0$ case has already been established.

    Fix some $\ell \neq 0$ with $k+|\ell|\leq N$, notice that $(k-1)+|\ell \pm 1| \leq N$. If $\lambda_i(b_0) > 0$, then we compute
    \begin{align*}
        \|(w_{k,\ell})_i\|_{z_{k,\ell},i} & \leq e^{-q/2} \|w_{k-1,\ell+1}\|_{z_{k-1,\ell+1}} \\
        & \leq e^{-q/2}B_{k-1,\ell+1} \\
        & \leq e^{(-1/2+\delta+\varepsilon)q}B_{k,\ell} \leq B_{k,\ell}.
    \end{align*}
    Similarly, if $\lambda_i(b_0) < 0$ we do a similar calculation, starting with $z_{k-1,\ell-1}$.

    If $\lambda_i(b_0) = 0$ and $\ell > 0$ then calculate, using the induction hypothesis on $\ell$, that
    \begin{align*}
        \|(w_{k,\ell})_i\|_{z_{k,\ell},i}&\leq e^{2\delta q} \|w_{k,\ell-1}\|_{z_{k,\ell-1}} \\
        & \leq e^{2\delta q}B_{k,\ell-1} \\
        & = e^{(2\delta-\varepsilon)q}B_{k,\ell} \leq B_{k,\ell}.
    \end{align*}
    If $\ell < 0$ then the same argument works, starting from $z_{k,\ell +1}$. This completes the induction, so all that is left is showing \eqref{eq:controlled_displacement} for $k = 0$.

    Since $z,z'$ belong to the same $\Wcal_N$-atom and $z\in K_0$, we have by Lemma~\ref{lem:suitable_partition} that
    \begin{equation*}
         \|w_{0,\ell}\|_{z_{0,\ell}} \leq \min\{1,C_qB(gz_{0,\ell})^{-1/\tau}\}
    \end{equation*}
    for every $|\ell|\leq 2N$ and $g\in F$. In particular, we can apply \eqref{eq:next_step_estimates} in this range. Let
    \begin{equation*}
        \Theta := \max_{|\ell |\leq 2N}\frac{\|w_{0,\ell}\|_{z_{0,\ell}}}{B_{0,\ell}},
    \end{equation*}
    and suppose for contradiction that $\Theta > 1$. Notice that $B_{0,\pm 2N} = B_0e^{\delta qj} \geq 1$ whereas by Lemma~\ref{lem:suitable_partition} we know that $\|w_{0,\pm 2N}\|_{z_{0,\pm 2N}} \leq 1$, and so the maximum cannot occur for $\ell = \pm 2N$, and we already established it cannot occur for $\ell =0$. So suppose the maximum is attained at $\ell_0$, and choose some $i$ such that $\|w_{0,\ell_0}\|_{z_{0,\ell_0}} = \|(w_{0,\ell_0})_i\|_{z_{0,\ell_0},i}$.

    If $\lambda_i(b_0) > 0$, then applying \eqref{eq:next_step_estimates} to $b^{-1}$ at $z_{0,\ell_0+1}$ gives 
    \begin{align*}
        \|w_{0,\ell_0}\|_{z_{0,\ell_0}} & \leq e^{-q/2}\|w_{0,\ell_0+1}\|_{z_{0,\ell_0+1}} \\
        & \leq e^{-q/2}\Theta B_{0,\ell_0+1} \\
        & \leq e^{(-1/2+\varepsilon)q}\Theta B_{0,\ell_0} < \Theta B_{0,\ell_0},
    \end{align*}
    a contradiction. Similarly if $\lambda_i(b_0) < 0$ we apply \eqref{eq:next_step_estimates} to $b$ at $z_{0,\ell_0-1}$.

    If $\lambda_i(b_0) = 0$ and $\ell_0 >0$, applying \eqref{eq:next_step_estimates} at $z_{0,\ell_0-1}$ gives
    \begin{align*}
        \|w_{0,\ell_0}\|_{z_{0,\ell_0}} & \leq e^{2\delta q}\|w_{0,\ell_0-1}\|_{z_{0,\ell_0-1}} \\
        & \leq e^{2\delta q}\Theta B_{0,\ell_0-1} \\
        & = e^{(2\delta-\varepsilon)q}\Theta B_{0,\ell_0} < \Theta B_{0,\ell_0},
    \end{align*}
    also a contradiction. The same argument works if $\ell_0 < 0$, and hence $\Theta \leq 1$, and the $k = 0$ case of the induction is complete. 
\end{proof}

    \section{Actions of lattices}
\label{sect:consequences}

In this section we prove Theorems~\ref{theo:superrigidity_argument_for_SL_n}, \ref{theo:C^1-derivative-growth-gap_imprecise}, and \ref{theo:C^1+tau_growth_gap_and_nonresonance_imprecise} listed in the introduction. To do this, we first recall some well-known facts about the relations between measure rigidity and USGD. Let $G$, $\Gamma$, and $\alpha$ be as in the start of Section~\ref{sect:root_estimate}, let $\Sigma$ be the root system associated to $T$ and $\Delta$ a choice of basis. Let $m = \dim M$.

We assume that $\bbG$ is $k$-split and simply-connected. The general $k$-split case follows easily from this special case.

\subsection{Measure rigidity}

The first fact we will need is that failure of USGD can be witnessed by a Haar lift with non-zero top Lyapunov exponent. This was one of the main innovations of the BFH strategy, see for example \cite[Proposition~4.7]{brown_zimmers_2020}. In our non-Archimedean setting, this was undertaken in \cite[Proposition~2.4]{cohen2026actionslatticespadicsarithmetic}. 

\begin{prop}
\label{prop:standard_conclusion_of_averaging_argument}
    Suppose that $\alpha$ fails to have USGD. Then there is an $A$-invariant, $A$-ergodic Haar lift $\mu$ and some $a\in A$ such that $\lambda_+(a,\mu;\Dcal) > 0$.
\end{prop}

Let $B$ be the Borel subgroup of $G$ associated to the choice of basis $\Delta$. In \cite[Lemma~3.4]{an_brown_zhang_2024_zimmers_conjecture_nonsplit}, it is shown that in fact one can construct a suitable Haar lift with extra invariance. The proof is technical, but carries over essentially unchanged in our setting, so we choose not to include it.

\begin{lem}[{\cite[Lemma~3.4]{an_brown_zhang_2024_zimmers_conjecture_nonsplit}}]
    \label{lem:A-inv_implies_P-inv}
    There is an $A$-invariant, $A$-ergodic Haar lift $\mu$ and some $a\in A$ such that $\lambda_+(a,\mu;\Dcal) > 0$ if and only if there is a $B$-invariant, $A$-ergodic Haar lift $\nu$ and some $a\in A$ such that $\lambda_+(a,\nu;\Dcal) > 0$.
\end{lem}

The following follows from essentially the same argument as the proof of \cite[Theorem~2.2]{cohen2026actionslatticespadicsarithmetic}, and is a consequence of Zimmer's cocycle superrigidity in the form stated in \cite[Theorem~1.4]{FisherMargulis2003}. We include the proof for the readers' benefit.

\begin{prop}
    \label{prop:zimmer_superrigidity_gives_USG-D}
    Let $\mu$ be a $G$-invariant measure on $M^\alpha$. Then for all $a\in A$ and every Lyapunov exponent, we have that $\lambda_i(a,\mu,z;\mathcal{D}) = 0$ almost everywhere.
\end{prop}

\begin{proof}
     We may assume that $\mu$ is $G$-ergodic, otherwise take a $G$-ergodic decomposition and the result applies to almost every component. Note that if $\mu$ is $A$-ergodic it is automatically $G$-ergodic, so by the version of Zimmer's cocycle superrigidity appearing in \cite[Theorem 1.4]{FisherMargulis2003} the cocycle $\mathcal{D}:G\times M^\alpha \to \GL(m,\bbR)$ is measurably cohomologous, up to compact error, to a continuous group homomorphism $G \to \GL(m,\bbR)$, which must be trivial. That is, there exists a measurable map $\Phi:M^\alpha \to \GL(m,\bbR)$ and a compact set $C\subset \GL(m,\bbR)$ such that
    \begin{equation*}
        \Phi(g\cdot z) (\mathcal{D}_zg) \Phi(z)^{-1} \in C
    \end{equation*}
    for all $g\in G$ and almost every $z\in M^\alpha$. If some $\lambda_i(a,\mu;\mathcal{D}) \neq 0$ this contradicts Poincaré recurrence to sets $X\subset M^\alpha$ on which the norms of $\Phi$ and $\Phi^{-1}$ are bounded.
\end{proof}

The following follows immediately from the proof of \cite[Theorem~6.2]{cohen2026actionslatticespadicsarithmetic}, which relies on the Avila-Viana invariance principle \cite[Theorem~B]{avila_extremal_2010}. It is closely related to similar statements in \cite{brown_c1_2022, Cantat2019, brown_entropy_2019}. Recall that the \emph{expanding horospherical subgroup} associated to some $a\in A$ is the subgroup
\begin{equation*}
    G_a^+:= \{g\in G: a^nga^{-n} \to e \text{ as } n \to -\infty\}.
\end{equation*}

\begin{theo}
\label{theo:zero_lyaps_give_invariance}
    Let $\mu$ be an $A$-invariant and $A$-ergodic Haar lift. Let $a\in A\setminus\{e\}$ be such that $\lambda_+(a,\mu;\mathcal{D}) = 0$. Then $\mu$ is $G_a^+$-invariant.
    In particular, if $G$ is simple and for some $a\in A\setminus \{e\}$ we have that $\lambda_+(a,\mu;\mathcal{D}) = \lambda_+(a^{-1},\mu;\mathcal{D}) = 0$, then $\mu$ is $G$-invariant.
\end{theo}

\subsection{The Superrigidity argument and the proof of Theorem~\ref{theo:superrigidity_argument_for_SL_n}}
\label{sect:superrigidity_argument}

We can now prove Theorem~\ref{theo:superrigidity_argument_for_SL_n}, which we record below for more general lattices in higher rank $k$-split groups.

\begin{theo}
    \label{theo:superrigidity_argument}
    Suppose that in fact the action is $\alpha:\Gamma \to \Diff^{r}(M)$ for some $r > 1$. Suppose that either
    \begin{enumerate}
        \item $m < c(G)$, or
        \item $m = c(G)$ and $\alpha(\Gamma)$ preserves a $C^1$-volume form. 
    \end{enumerate}
    Then $\alpha(\Gamma)$ preserves a $C^{r-1-\varepsilon}$-Riemannian metric for every $\varepsilon>0$.
\end{theo}

This uses an argument inspired by \cite{an_brown_zhang_2024_zimmers_conjecture_nonsplit}. We first recall how USGD is used to obtain the conclusion of Theorem~\ref{theo:superrigidity_argument}. This is an application of Strong Property (T); note that the groups we are studying satisfy it by \cite{Laf08, Liao}, see also \cite[Theorem~1.4]{delaSalle19}. The following is \cite[Theorem~2.4]{brown_zimmers_2020}, see also \cite[Theorem~3.2]{an_brown_zhang_2024_zimmers_conjecture_nonsplit} for the argument in $C^{1+\tau}$-regularity.

\begin{theo}
\label{theo:Strong_Property_T}
    Let $\alpha:\Gamma \to \Diff^{r}(M)$ be an action, for some $r >1$. Suppose that the action has USGD and that $\Gamma$ has Strong property (T). Then for every $\varepsilon > 0$, there is a non-trivial $C^{r-1-\varepsilon}$-Riemannian metric preserved by the action.
\end{theo}

Before proving Theorem~\ref{theo:superrigidity_argument}, we state two key propositions we will need.

\begin{prop}
\label{prop:superrigidty_argument}
    Suppose that $\mu$ is an $A$-invariant Haar lift. Suppose further that there is some higher-rank simple subgroup $H\leq G$ with $A\cap H \neq \{e\}$ such that $\mu$ is invariant under $H$. Then $\mu$ is $G$-invariant.
\end{prop}

\begin{proof}
       Restrict $\mathcal{D}$ to $H$ and apply Proposition~\ref{prop:zimmer_superrigidity_gives_USG-D} to almost every $H$-ergodic component. We obtain that for every $a\in A\cap H$, we have that $\lambda_i(a,\mu,z;\mathcal{D}) = 0$ for every $i$ and almost every $z$. Since $A\cap H \neq \{e\}$, in particular we have some $a\in A$ such that $\lambda_+(a,\mu,z;\mathcal{D}) = \lambda_+(a^{-1},\mu,z;\mathcal{D}) = 0$, so by Theorem~\ref{theo:zero_lyaps_give_invariance} applied to almost every $A$-ergodic component of $\mu$ we have the result.
\end{proof}

\begin{prop}
\label{prop:root_counting_c(G)}
    Let $\mu$ be a $B$-invariant Haar-lift that is not $G$-invariant. Then
    \begin{equation*}
        |\{\beta\in \Sigma^+:\mu \text{ is not } U_{-\beta}\text{-invariant}\} \geq c(G)
    \end{equation*}
\end{prop}

\begin{proof}
    Since $B\leq \operatorname{Stab}_G(\mu)$, we have some $I\subsetneq \Delta$ such that $\operatorname{Stab}_G(\mu) = P_I$. Notice that the elements of $I$ are pairwise orthogonal, indeed otherwise there are two adjacent simple roots $\beta,\gamma \in I$ such that $\mu$ is invariant under the rank-two simple subgroup $H = \langle U_{\pm \beta}, U_{\pm \gamma}\rangle$, which contradicts Proposition~\ref{prop:superrigidty_argument}. This gives the result, by the definition of $c(G)$.
\end{proof}

\begin{proof}[Proof of Theorem~\ref{theo:superrigidity_argument}]
    By Theorem~\ref{theo:Strong_Property_T}, it suffices to show that $\alpha$ has USGD. Suppose that this fails, so by Proposition~\ref{prop:standard_conclusion_of_averaging_argument} and Lemma~\ref{lem:A-inv_implies_P-inv} there exists a $B$-invariant Haar lift $\mu$ with a nonzero fiber Lyapunov exponent. By Proposition~\ref{prop:zimmer_superrigidity_gives_USG-D} $\mu$ is not $G$-invariant. We may assume that $\mu$ is $A$-ergodic; indeed take an $A$-ergodic component with nontrivial top Lyapunov exponent, it is still $B$-invariant by the Mautner phenomenon. Let 
    \begin{equation*}
        \Pi:= \{\beta\in \Sigma^+:\mu \text{ is not } U_{-\beta}\text{-invariant}\},
    \end{equation*}
    by Proposition~\ref{prop:root_counting_c(G)} we know that $|\Pi| \geq c(G)$. Since nonresonance implies invariance (Theorem~\ref{theo:resonance}), for every $\beta \in \Pi$ there exists a fiber Lyapunov functional $\lambda_\beta = -c_\beta \beta$, where $c_\beta >0$. These functionals are pairwise distinct (since $\Sigma$ is reduced), so $\dim M \geq |\Pi| \geq c(G)$, giving (a).

    For (b), we have that $\dim M = |\Pi|$ and so the $\lambda_\beta$ exhaust all the fiber Lyapunov exponents, each with multiplicity one. Since $\alpha$ preserves a volume form, we have that $0 = \sum_i \lambda_i = -\sum_{\beta\in \Pi}c_\beta \beta$, which is a contradiction.
\end{proof}

\begin{rem}
    As briefly remarked in the introduction, the proof of Theorem~\ref{theo:superrigidity_argument} in higher regularity could instead be achieved by using \cite[Theorem~1.4]{LeeMiller2026} once the existence of a $G$-invariant measure is established, without needing to worry about USGD.
\end{rem}

We mention the condition that guarantees that an action by isometries will be finite. This is standard, see for example \cite[\S~2.3]{brown_zimmers_2020}, or \cite[\S~2]{cohen2026actionslatticespadicsarithmetic} for a proof in our non-Archimedean setting. 

\begin{prop}
\label{prop:d(G)}
    Let $\alpha:\Gamma \to \Diff^1(M)$ be an action such that $\alpha(\Gamma)$ preserves some H\"{o}lder continuous Riemannian metric. If $\dim(M) < d(G)$ then $\alpha(\Gamma)$ is finite.
\end{prop}

Notice in Appendix~\ref{appendix:table_of_c(G)} that for all but finitely many cases we have that $d(G) < c(G)$, and so the above Proposition combines well with Theorem~\ref{theo:superrigidity_argument}.

\subsection{The Proof of Theorem~\ref{theo:C^1-derivative-growth-gap_imprecise}}

We first state the general form of Theorem~\ref{theo:C^1-derivative-growth-gap_imprecise} which we will prove. Recall the definition of $e_\infty(a)$ from the introduction.

\begin{theo}[Derivative-growth gap]
\label{theo:C^1-derivative-growth-gap}
    Let $\alpha:\Gamma\to \Diff^1(M)$ be an action. Either $\alpha$ has USGD, or 
    \begin{equation*}
     \max_{\beta\in \Sigma}\beta(a) \leq  e_\infty(a)
    \end{equation*}
    for all $a\in A \setminus\{e\}$. In particular, if for some $a\in A\setminus \{e\}$ and $k\in \bbN$ we have
    \begin{equation*}
        \max_{\beta\in \Sigma}\beta(a) > \frac{1}{k}\int_{X}e(\gamma_x(a^k))\, dm_X(x)
    \end{equation*}
    then $\alpha$ has USGD.
\end{theo}

We first record the following elementary observation. Recall that the \emph{highest root} in $\Sigma$ for the basis $\Delta$ is the unique positive root $\delta = \sum_{\beta\in \Delta} c_\beta \beta$ with $\sum c_\beta$ maximal.

\begin{lem}
\label{cor:highest_root}
    Let $\delta$ denote the highest root in $\Sigma$. Suppose that $\alpha$ fails to have USGD. Then there exists a $B$-invariant, $A$-ergodic Haar lift $\mu$ which fails to be $U_{-\delta}$-invariant.
\end{lem}

\begin{proof}
    Let $\mu$ be the measure in the conclusion of Lemma~\ref{lem:A-inv_implies_P-inv}, by Proposition~\ref{prop:zimmer_superrigidity_gives_USG-D} it cannot be $G$-invariant. So there exists some $I \subsetneq \Delta$ such that $\operatorname{Stab}_G(\mu) = P_I$, but for all such $I$ clearly $U_{-\delta} \not\subset P_I$, by taking the $A$-ergodic decomposition of $\mu$ we get the result.
\end{proof}

The highest root is useful for us, since in Theorem~\ref{theo:root_estimate} it restricts the possible values of $h$.

\begin{lem}
    \label{lem:recurrence}
    Let $\mu$ be a $B$-invariant, $A$-ergodic Haar lift which fails to be $U_{-\delta}$-invariant. Let $b\in A\setminus \{e\}$ be such that $\delta(b) = 0$, and $\beta(b) \neq 0$ for every $\beta \in \Sigma\setminus \{\pm \delta\}$. Then in the notation of Section~\ref{sect:isometric_ergodic_decomp} (applied to the root group $U_{-\delta}$) we have that $h = 0$ almost everywhere.
\end{lem}

\begin{proof}
    Since $\Sigma$ is reduced, such a $b$ exists. Since $\delta$ is not a simple root, we have that $\beta(b)\neq 0$ for every $\beta\in\Delta$, and so by the Mautner phenomenon almost every $b$-ergodic component of $\mu$ is $U_\beta$-invariant for every $\beta\in\Delta$. In particular, almost every $b$-ergodic component is $U_\delta$-invariant. Suppose that $h >0$, then for almost every $z$ there exists some $t\neq 0$ such that
    \begin{equation*}
        u_{-\delta}(t)_*e_b(z) = e_b(z).
    \end{equation*}
    Recall that if we let $w_\delta(t) = u_{-\delta}(t)u_\delta(-t^{-1})u_{-\delta}(t)$, we have the identity
    \begin{equation*}
        w_\delta(t)U_\delta w_\delta(t)^{-1} = U_{-\delta}.
    \end{equation*}
    Since $w_\delta(t)$ and $U_\delta$ preserve $e_b(z)$, we conclude that so does $U_{-\delta}$. Integrating over the $b$-ergodic components we obtain that $\mu$ is $U_{-\delta}$-invariant, a contradiction.
\end{proof}

\begin{proof}[Proof of Theorem~\ref{theo:C^1-derivative-growth-gap}]
    Notice first that $e_\infty$ is invariant under the Weyl group action, since the derivatives of Weyl group elements are uniformly bounded. Suppose that $\alpha$ fails to have USGD, by Proposition~\ref{prop:standard_conclusion_of_averaging_argument}, Lemma~\ref{lem:A-inv_implies_P-inv}, and Lemma~\ref{cor:highest_root} there exists a $B$-invariant, $A$-ergodic Haar lift which is not $U_{-\delta}$-invariant, where $\delta$ is the highest root in $\Sigma$. 
    
    Fix any $a\in A \setminus \{e\}$, and let $a^-$ be the unique element in the Weyl group orbit of $a$ in the closed negative Weyl chamber. Notice that $-\delta(a^-) = \max_{\beta\in \Sigma}\beta(a) > 0$. By Theorem~\ref{theo:root_estimate}, using a $b$ as in Lemma~\ref{lem:recurrence}, we have that
    \begin{equation*}
        -\delta(a^-) + \ent{a^-}{\Fcal\vee \Ecal_b} \leq \sum_{\lambda_i(a^-) > 0}d_i\lambda_i(a^-)
    \end{equation*}
    Consequently by Corollary~\ref{cor:sum_of_lyapunovs_as_limit} and the fact that $e_\infty$ is invariant under the Weyl group we have that
    \begin{equation*}
        \max_{\beta \in \Sigma}\beta(a) = -\delta(a^-) \leq \sum_{\lambda_i(a^-) > 0}d_i\lambda_i(a^-) \leq e_\infty(a^-) = e_\infty(a),
    \end{equation*}
    whence the Theorem.
\end{proof}

We record without proof a $C^{1+\tau}$-analogue of Theorem~\ref{theo:C^1-derivative-growth-gap}, which follows along similar lines, replacing Theorem~\ref{theo:root_estimate} with the resonance estimate Theorem~\ref{theo:resonance}. For any $a\in A$ recall that we let $a^+$ denote the unique element in the Weyl group orbit of $a$ in the closed positive Weyl chamber. The following clearly implies Theorem~\ref{theo:C^1+tau_growth_gap_and_nonresonance_imprecise}.

\begin{theo}
\label{theo:C^1+tau_growth_gap_and_nonresonance}
    Suppose that $G = \bbG(k)$ is $k$-split, and that in fact the action is $\alpha:\Gamma \to \Diff^{1+\tau}(M)$ for some $\tau > 0$. Then either $\alpha$ has USGD, or there exists some $I \subsetneq \Delta$ consisting of pairwise orthogonal roots such that $|\Sigma^+ \setminus I| \leq m$, and for every $a\in A$ we have
    \begin{equation*}
     \sum_{\beta\in \Sigma^+ \setminus I}\beta(a^+) \leq  e_\infty(a).
    \end{equation*}
\end{theo}

	\appendix
	% %No include otherwise Appendix header in TOC will be beneath first appendix!
	\section{Numerology}
\label{appendix:table_of_c(G)}

Here is a table of the values of $c(G)$ and $d(G)$ for the simply connected split absolutely almost simple groups over non-Archimedean local fields of characteristic 0, as well as their ranks.

\begin{table}[h]
\centering
\renewcommand{\arraystretch}{1.15}
\begin{tabular}{|c|c|c|c|c|}
\hline
\textbf{Type} & \textbf{Group} & $\operatorname{rank}_k(G)$
& $d(G)$
& $c(G)$ \\
\hline

$A_n,\ n\geq 1$
& $\SL_{n+1}(k)$ & $n$ & $2n^{(*)}$ & $\lfloor n^2/2\rfloor$ \\
\hline
$B_n,\ n\geq 2$
& $\operatorname{Spin}_{2n+1}(k)$ & $n$ & $2n$ & $n^2-\lceil n/2\rceil$ \\
\hline
$C_n,\ n\geq 3$
& $\Sp_{2n}(k)$ & $n$ & $4n-4$ & $n^2-\lceil n/2\rceil$ \\
\hline
$D_n,\ n\geq 4$
& $\operatorname{Spin}_{2n}(k)$ & $n$ & $2n-1$ & $n(n-1)-\lfloor n/2\rfloor-1$ \\
\hline
$E_6$
& $E_6(k)$ & $6$ & $26$ & $33$ \\
\hline
$E_7$
& $E_7(k)$ & $7$ & $54$ & $59$ \\
\hline
$E_8$
& $E_8(k)$ & $8$ & $112$ & $116$ \\
\hline
$F_4$
& $F_4(k)$ & $4$ & $16$ & $22$ \\
\hline
$G_2$
& $G_2(k)$ & $2$ & $6$ & $5$ \\
\hline
\end{tabular}

\caption{}
\label{tab:values_for_split_padic_groups}
\end{table}

\noindent $^{(*)}$ For type $A_3$, $d(G)=5$. This is due to the exceptional isogeny coming from the double cover $\SU_{4} \to \SO_6$.
	
	% % %\input{\relPath appendix_B}
	
	% % %\input{\relPath appendix_C}
	
	% \addcontentsline{toc}{section}{References}
	\printbibliography[title=References]
\end{document}